\documentclass[11pt]{amsart}
\usepackage[T1]{fontenc}
\usepackage{lmodern}
\usepackage[margin=1.1in]{geometry}
\usepackage{amsmath,amssymb,amsthm,mathtools,mathrsfs}
\usepackage{booktabs,array,longtable,enumitem,microtype}
\usepackage{xcolor}
\usepackage[colorlinks=true,linkcolor=blue,citecolor=blue,urlcolor=blue]{hyperref}
\usepackage{xurl}
\setlist{topsep=4pt,itemsep=2pt,parsep=0pt}
\numberwithin{equation}{section}
\newtheorem{theorem}{Theorem}[section]
\newtheorem{proposition}[theorem]{Proposition}
\newtheorem{lemma}[theorem]{Lemma}
\newtheorem{corollary}[theorem]{Corollary}
\theoremstyle{definition}

\theoremstyle{remark}

\newcommand{\R}{\mathbb R}

\newcommand{\Z}{\mathbb Z}
\newcommand{\T}{\mathbb T}
\newcommand{\E}{\mathbb E}
\newcommand{\PP}{\mathbb P}
\newcommand{\Var}{\operatorname{Var}}
\newcommand{\cum}{\operatorname{cum}}

\title[Gaussian and Brownian limits at zero topological entropy]{Gaussian and Brownian limits in real-analytic dynamics of zero topological entropy}
\author{Matthew J. Colbrook}
\address{Department of Applied Mathematics and Theoretical Physics,
University of Cambridge, Wilberforce Road, Cambridge CB3 0WA, UK}
\email{m.colbrook@damtp.cam.ac.uk}
\author{George Stepaniants}
\address{Department of Applied Mathematics and Theoretical Physics,
University of Cambridge, Wilberforce Road, Cambridge CB3 0WA, UK}
\curraddr{Courant Institute of Mathematical Sciences, New York University,
251 Mercer Street, New York, NY 10012, USA}
\email{gs852@cam.ac.uk}
\date{9 December 2026}
\begin{document}
\raggedbottom

\begin{abstract}
We construct a real-analytic flow on a closed five-dimensional manifold.
The flow and its time-$1/m$ maps, $m=1,2,\ldots$, have zero topological
entropy and preserve a common analytic volume form of mass one.
For each system we prove joint Brownian limits for the rescaled paths
of centred smooth observables and the classical scalar central limit
theorem (CLT) for centred $C^5$ observables. Each system admits an
analytic observable of positive limiting variance. The flow solves a
problem posed by Dolgopyat, Fayad and Kanigowski, and its time-one map
answers Thouvenot's question of whether a smooth volume-preserving
diffeomorphism with the classical CLT for all smooth observables must
have positive metric entropy. The time-$1/m$ maps converge to the
identity in $C^\infty$ as $m\to\infty$.
Sublinear Birkhoff sums of a step function over a self-similar interval
exchange give the entropy bound. Counting partial sums near their maximum
controls close returns of the fibre cocycle and hence correlations.
Abel--Jacobi coordinates give explicit equations on a compact
real-analytic five-dimensional submanifold of $\mathbb R^{20}$.
On the chosen base surface, the cohomology classes of closed one-forms of
mean zero along the base flow have a single expanding direction under
Rauzy induction. The flow associated with a mean-zero closed analytic
one-form satisfies the weak invariance principle for all smooth
observables exactly when the form's class has a nonzero component in
this direction. When this component vanishes, an observable from a Laplace
eigenfunction has a nondegenerate limit on the scale $T^s$, $1/2<s<1$.
We determine how its limiting variance grows as the form tends to zero
along the expanding direction. Varying the interval exchange gives
infinitely many growth exponents for the integral of the form along
the base flow.
\end{abstract}
\maketitle
\setcounter{tocdepth}{1}
\tableofcontents

\section{Introduction}\label{main:introduction}
We show that a real-analytic volume-preserving flow and its time-one map
can both have zero topological entropy and satisfy the classical central
limit theorem (CLT) for every smooth observable. We construct the flow
on a closed five-dimensional manifold, answering a question of Dolgopyat,
Fayad and Kanigowski \cite[p.~3]{DFK}.

The time-one map is the first $C^\infty$ volume-preserving diffeomorphism
to satisfy this CLT at zero topological entropy. This work answers Thouvenot's
question of whether a smooth volume-preserving diffeomorphism with the
CLT for every smooth observable must have positive metric entropy.
In his 2026 ICM lecture, Kanigowski asked for a $C^\infty$ diffeomorphism
with zero entropy and the classical CLT \cite[Section~4.2 and Problem~5.6]{Kan}.

Throughout, smooth means $C^\infty$, and $\lambda(A)$ denotes the integral
of $A$ with respect to a probability measure $\lambda$. Observables in the
limit theorems are real-valued and have mean zero for the specified invariant
measure. For vector-valued observables this convention applies to each
coordinate. For a map $P$, the Birkhoff sum of $a$ is
$S_j^P a=\sum_{i=0}^{j-1}a\circ P^i$. For a flow $\Phi$ with generator
$V$, the corresponding ergodic integral is
$I_u^\Phi A=I_u^V A=\int_0^u A\circ\Phi_v\,dv$.

The weak invariance principle (WIP) is convergence in distribution in
$C([0,1])$ of the paths
\begin{equation}\label{main:polygon}
 j/n\longmapsto n^{-1/2}S_j^P a\quad(0\le j\le n),\qquad
 t\longmapsto T^{-1/2}I_{Tt}^\Phi A\quad(0\le t\le1)
\end{equation}
to $\sigma\mathcal B$, where $\mathcal B$ is standard Brownian motion
and the discrete-time path is linearly interpolated. The scalar CLT
requires convergence at $t=1$ to $\mathcal N(0,\sigma^2)$. The variance
may vanish for an individual observable. In Thouvenot's question it must
be positive for at least one observable \cite[Definition~2.4]{Kan}.
For $d$ observables the joint WIP means convergence in
$C([0,1],\mathbb R^d)$ to a Brownian motion whose covariance matrix may
be singular.

\begin{theorem}[Five-dimensional examples]\label{main:existence}\label{stat:five}
There are a closed genus-two surface $\Sigma$ and a closed orientable
hyperbolic surface $L$ such that the closed, connected, orientable
five-manifold $S=\Sigma\times T^1L$ admits a real-analytic vector field
$W$ and a positive analytic volume form $\nu$ of total mass one with the
following properties. The flow $\Phi^W$, its time-one map $Q$, and each map
$R_m=\Phi^W_{1/m}$, $m=1,2,\ldots$, preserve $\nu$ and have zero topological
entropy. For each of these systems the WIP holds jointly for every finite
collection of smooth observables, the scalar CLT holds for every $C^5$
observable, and some real-analytic observable has positive limiting
variance. Moreover, $R_m^m=Q$ and $R_m\to\operatorname{id}_S$ in $C^\infty$.
\end{theorem}

The hyperbolic surface $L$ can also be taken to have genus two.
Corollary~\ref{stat:euclidean} uses the Abel--Jacobi maps of the two
surfaces to give coordinates for this example in $\mathbb R^{20}$.

\subsection{Earlier results}\label{main:background}
Gaussian limits for a single observable are possible under much weaker
hypotheses. In an ergodic invertible system of positive entropy,
Sinai's factor theorem gives a nonconstant two-valued measurable observable
whose iterates are independent \cite{Sinai}. Every ergodic aperiodic
probability-preserving system admits a centred $L^2$ observable whose sums,
divided by their standard deviation, converge to a standard Gaussian,
as Burton and Denker showed \cite{BD}. For each irrational circle rotation, Lacey constructed
a continuous observable whose sums, divided by $\sqrt n$, converge in law
to a standard Gaussian \cite{Lacey}. For general ergodic aperiodic systems,
Kosloff and Voln\'y obtained a lattice
local limit theorem at the $\sqrt n$ scale for an integer-valued $L^2$
observable \cite{KV}.

For smooth diffeomorphisms of closed
surfaces with positive topological entropy, Buzzi, Crovisier and Sarig
proved an almost sure invariance principle for centred H\"older observables
under each ergodic measure of maximal entropy \cite[Theorems~A and~11.19]{BCS}.
Exponential mixing for a smooth invariant volume implies the Bernoulli
property for $C^{1+\alpha}$ diffeomorphisms of compact manifolds, $\alpha>0$,
by a theorem of Dolgopyat, Kanigowski and Rodriguez Hertz \cite{DKRH}.
The Bernoulli property alone allows smooth observables for which the classical
CLT fails \cite[Appendix~C, example~(5)]{DDKN}.

For each integer $r\ge1$, Dolgopyat, Dong, Kanigowski and
N\'andori constructed a $C^r$ diffeomorphism of zero topological entropy
satisfying the classical CLT for all $C^r$ observables
\cite[Theorems~1.3(b) and 2.3]{DDKN}, \cite[Theorem~4.5(C3)]{Kan}.
The dimension of their examples grows with $r$. They left open the
construction of a $C^\infty$ example \cite[Problem~D.1(a)]{DDKN}.

In continuous time, the same authors constructed an analytic flow of zero
metric entropy with Gaussian fluctuations on the scale $T/(\log T)^{1/4}$
\cite[Theorem~1.3(a)]{DDKN}. A smooth flow with zero metric entropy for
its invariant volume can satisfy the classical $\sqrt T$ CLT for all $C^3$
observables, as Dolgopyat, Fayad and Kanigowski showed \cite[Theorem~A]{DFK}.
The fibre over a fixed point of their base supports a measure of positive
entropy, so their flow has positive topological entropy \cite[p.~3]{DFK}.
For the flow and maps of Theorem~\ref{main:existence}, the variational
principle gives zero metric entropy for every invariant probability measure.

\subsection{Dependence on the closed one-form}
With the two surfaces of Theorem~\ref{main:existence} fixed, we
characterise the closed one-forms on $\Sigma$ for which the weak
invariance principle holds.
Let $X$ denote the vector field of the area-preserving base flow on
$\Sigma$, and let $\mu_\Sigma$ denote normalised area on $\Sigma$. The
first-return map of the base flow on a transverse interval is a
self-similar exchange of five intervals.
The homogeneous space $N=T^1L=\Gamma\backslash\mathrm{PSL}_2(\R)$
has Haar probability measure $m_N$. The product measure on $S$ is
$m_S=\mu_\Sigma\otimes m_N$.

Each analytic closed one-form $\vartheta$ on $\Sigma$ defines a vector field
on $S$ by
\[
 V_\vartheta=X+\vartheta(X)A+U,\qquad
 A=\operatorname{diag}(1/2,-1/2),\qquad
 U=\begin{pmatrix}0&1\\0&0\end{pmatrix}.
\]
Here $A$ and $U$ generate the right actions of the diagonal and unipotent
one-parameter subgroups on $N$. The \emph{height} of a base orbit segment
is the integral of $\vartheta(X)$ along it. Its exponential is the dilation
factor of the affine motion on the fibre. Suppose that $\vartheta$ has
zero mean, that is, $\mu_\Sigma(\vartheta(X))=0$. By
Lemma~\ref{bnd:cohomology}, its class has a unique decomposition
\[
 [\vartheta]=c[\xi_+]+d[\xi_-]+q[\omega].
\]
Closing a return orbit segment by a segment of the transversal gives
one cycle for each exchanged interval, up to homology. The period vectors
of $\xi_+$ and $\xi_-$ on these five cycles are left eigenvectors of the
matrix for one period of Rauzy induction, with eigenvalues $\eta>1$ and
$\eta^{-1}$, respectively. The form $\omega$ satisfies $\omega(X)=0$.
Thus $c$ is the coefficient of the expanding class. For any positive
smooth function $k$ on $S$, the time-changed vector field $V_\vartheta/k$
preserves the probability measure $\nu_k=k\,m_S/m_S(k)$.
Theorem~\ref{main:existence} uses $\vartheta=\xi_+$ and a particular time
change defined by the circle extension in Section~\ref{con:homogeneous}.

To distinguish $c=0$ from $c\ne0$, choose $L$ with a Laplace eigenvalue
$s(1-s)$, $1/2<s<1$, and let $b$ be the lift to $N$ of a nonzero real
eigenfunction for this eigenvalue. We also denote its pullback to $S$ by $b$.

\begin{theorem}[Fixed-base classification]\label{main:criterion}\label{bnd:classification}
Let $\vartheta$ be a closed analytic one-form on $\Sigma$ with
$\mu_\Sigma(\vartheta(X))=0$, and let $c$ be the coefficient of $[\xi_+]$
in $[\vartheta]$. For every positive smooth function $k$ on $S$, the flow
$\Phi$ of $V_\vartheta/k$ is ergodic with respect to $\nu_k$ and has zero
topological entropy.
The following three conditions are equivalent.
\begin{enumerate}[label=\textup{(\roman*)},nosep]
\item $c\ne0$.
\item Every smooth observable satisfies the scalar CLT for $\Phi$.
\item Every finite collection of smooth observables satisfies the joint WIP
for $\Phi$.
\end{enumerate}
Suppose $c\ne0$. Then $b/k$ has positive limiting variance.
In the circle extension of $V_\vartheta$ constructed in
Section~\ref{con:homogeneous}, let $k_\circ$ denote the rate of change
of the circle coordinate. The time-one and time-$1/m$ maps of the flow of
$V_\vartheta/k_\circ$, $m\ge1$ an integer, satisfy the joint WIP for
smooth observables under $\nu_{k_\circ}$. Each map admits a smooth
observable of positive limiting variance.

When $c=0$, the paths $T^{-s}I_{Tt}^\Phi(b/k)$ have a nondegenerate
functional limit. The variables $T^{-1/2}I_T^\Phi(b/k)$ fail to be tight.
For every $h\ne0$ there is a smooth observable for which the scalar CLT
fails for $\Phi_h$. This observable can be chosen analytic when $k$ is analytic.
\end{theorem}

The limiting process at $c=0$ is a constant multiple of the one obtained
by Bufetov and Forni for the horocycle flow
\cite[Theorem~1.4 and Remark~1.4]{BF}. For $\vartheta=c\xi_+$ and fixed $k$,
Appendix~\ref{var:section} proves that
\[
 \sigma_c^2(b/k)\asymp |c|^{-(2s-1)/\alpha_h}
 \qquad(c\to0,\ c\ne0),
\]
where $\Lambda$ is the Perron eigenvalue of the induction matrix and
$\alpha_h=\log\eta/\log\Lambda$ is the height growth exponent.

\subsection{Outline of the proof}
The return map of the base flow to the transverse interval $I$ is the
exchange $\mathcal T$. In the auxiliary circle extension with fibre $Y$,
the corresponding return map $\mathcal P$ acts on $I\times Y$. The level
$p=0$ of the circle coordinate is a copy of $S$, and its return map is
$Q$. Using the increasing lift of $p$ as time makes $Q$ the time-one
map of $W$.

For generalised $(T,T^{-1})$ transformations, mixing in the fibre gives
correlation estimates for observables of mean zero on each fibre. The
estimates depend on the probability that the driving cocycle lies near the
identity at a given time \cite{DDKNmix}, as in the constructions of
\cite{DDKN,DFK}. Our affine cocycle has dilation $e^{H_t}$, where $H_t$
is the height accumulated by time $t$.
Self-similarity of the interval exchange gives a uniform height bound
of order $(1+t)^{\alpha_h}$ with $\alpha_h<1/2$
(Section~\ref{con:construction}). It follows that the derivatives of the
fibre maps grow subexponentially and that the skew product has zero
topological entropy (Section~\ref{con:homogeneous}).

To count close returns of the affine cocycle for the weak invariance
principle, we use the horizontal displacement $\int_s^t e^{H_u}\,du$
between return times $s<t$.
If the two affine positions are close in the hyperbolic plane, this
displacement forces both endpoint heights to be near the intervening
maximum. We therefore count prefix sums near their maximum in the return
words (Section~\ref{con:occupationsection}).
We condition on the base point and use this count and multiple mixing
in the fibre (Section~\ref{con:mixingsection}) to estimate the conditional
cumulants. Integration over the base and a fourth-moment bound for
tightness give the weak invariance principle for $\mathcal P$
(Section~\ref{stat:probability}). Estimates on the roof function transfer
the limit to continuous time. A separate estimate of the sum over Fourier
modes gives the scalar CLT for $C^5$ observables (Section~\ref{stat:suspension}).

Section~\ref{stat:transfers} transfers the limit laws to the flow of $W$
and to $Q$ by time changes, then groups iterates to obtain the laws for
the roots of $Q$. It also gives the equations in Abel--Jacobi coordinates
and constructs the infinite family of examples.

For the classification in Section~\ref{bnd:section}, the height of a
mean-zero form differs from $c$ times the height of $\xi_+$ by a bounded
function. When $c$ vanishes, a comparison with the horocycle flow gives
the limiting process on the scale $T^s$.

\section{The surface flow and its height}\label{con:construction}

We construct the surface flow as a suspension over a self-similar interval
exchange. The return words determine both the periods of
the height form and the growth of its integral along the flow.

\subsection{The return words}
Let \(I=[0,1)\). Consider the exchange that reverses the order of five
intervals, labelled \(1,\ldots,5\) from left to right. The closed Rauzy
path \(000101100101\), with \(0\) for a top win and \(1\) for a bottom
win, has winner--loser pairs \(51,52,53,45,54,15,14,31,32,13,21,12\).
For a pair \(uv\), let \(E_{uv}\) be the matrix unit in row \(u\),
column \(v\), and let \(I_5\) be the identity matrix. The ordered product
of the length matrices \(I_5+E_{uv}\) is
\begin{equation}
P=
\begin{pmatrix}
1&1&1&1&1\\
1&2&0&0&0\\
2&3&2&0&0\\
0&0&0&2&1\\
4&6&3&2&2
\end{pmatrix}.
\label{con:periodmatrix}
\end{equation}
The matrix \(P\) is primitive since \(P^3>0\). Let \(\Lambda\) be its
Perron eigenvalue and \(\ell=(\ell_a)_{a=1}^5\) its positive right eigenvector
with \(\sum_a\ell_a=1\). The corresponding interval exchange \(\mathcal T\)
acts on the half-open interval \(I_a\) of length \(\ell_a\) by translation
through \(\delta_a=\mathcal{T}x-x\).
Starting from \(\Lambda^{-1}\ell\) and reversing the Rauzy steps recovers
\(\ell\). At each step the winning interval is strictly longer than the
losing interval. Thus the first-return map
on \(\Lambda^{-1}I\) is a rescaled copy of \(\mathcal T\) \cite{Rauzy}.
Since the exchange is of periodic type, its unique invariant probability
measure is Lebesgue measure \(dx\) \cite[Remark~2.1]{CF}. Let \(D\) be the set of interval endpoints,
including \(1\). An orbit is regular if it avoids \(D\), which excludes
only countably many initial points.

The Birkhoff sums \(S_j f=S_j^{\mathcal T} f\) of a function \(f\) on \(I\)
are defined for negative indices by \(S_{-j} f(x)=-S_j f(\mathcal{T}^{-j}x)\)
for \(j>0\), with \(S_0 f=0\). For \(x\in\Lambda^{-1}I_a\), the
successive interval labels from \(x\) until just before its first
return to \(\Lambda^{-1}I\) form the return word \(w(a)\).
Appending the winner's itinerary to the loser's at a top win and
prepending it at a bottom win gives
\begin{equation}
w(1)=15352535,\quad w(2)=153525352535,\quad
w(3)=153535,\quad w(4)=15445,\quad w(5)=1545.
\label{con:returnwords}
\end{equation}
The substitution \(w\) acts on words by concatenation, and \(|W|\) denotes
the length of \(W\). After \(k\) periods of induction, the levels of the
Rokhlin towers are the intervals \(\mathcal{T}^s(\Lambda^{-k}I_a)\),
\(0\le s<|w^k(a)|\). Each has length \(\Lambda^{-k}\ell_a\), and together
they partition \(I\) up to endpoints. These partitions refine one another.
Column \(a\) of \(P^k\) gives the number of occurrences of each letter
in \(w^k(a)\). By the Perron--Frobenius theorem,
\begin{equation}
 c_{\rm w}\Lambda^k\le |w^k(a)|\le C_{\rm w}\Lambda^k .
 \label{con:wordlength}
\end{equation}

\begin{lemma}[Symbolic height and discrepancy]\label{con:eigenvalues}\label{con:discrepancy}
The Perron eigenvalue \(\Lambda>5\) has degree four. Its minimal polynomial
has roots \(\Lambda^{\pm1}\) and \(\eta^{\pm1}\), with \(5/3<\eta<2\).
Let \(E=\mathbb Q(\Lambda)\) and let \(\iota:E\to\mathbb R\) be the
embedding sending \(\Lambda^{-1}\) to \(\eta\).
Define \(h_a=\iota(\delta_a)\) and extend \(h\) additively to words.
For \(W=a_1\cdots a_n\), its prefix sums are \(p_j(W)=\sum_{i=1}^j h_{a_i}\),
\(0\le j\le n\), with \(p_0(W)=0\).
Then
\begin{align}
 h(w^k(a))&=\eta^k h_a,\label{con:eigenheight}\\
 \max_{s,t}|p_s(w^k(a))-p_t(w^k(a))|&\le C\eta^k .\label{con:wordoscillation}
\end{align}
On each regular itinerary \(W\) the prefix sums are distinct. The
height exponent is \(\alpha_h=\log_\Lambda\eta<1/2\).
For every function \(v\) of bounded variation on \(I\) with
\(\int_I v\,dx=0\) and every \(\gamma>\alpha_h\),
\begin{equation}
 \|S_n^{\mathcal T} v\|_\infty\le C_\gamma n^\gamma\operatorname{TV}(v),
 \label{con:bvbound}
\end{equation}
where \(\operatorname{TV}\) denotes total variation.
\end{lemma}

\begin{proof}
The characteristic polynomial of \(P\) is
\((x-1)(x^4-8x^3+15x^2-8x+1)\). For the quartic the substitution
\(y=x+x^{-1}\) gives \(y_\pm=4\pm\sqrt3\). Both exceed two, so
\(x+x^{-1}=y_+\) has roots \(\Lambda^{\pm1}\) and
\(x+x^{-1}=y_-\) has roots \(\eta^{\pm1}\), with \(\Lambda>\eta>1\).
The norm of \(y_+^2-4\) from \(\mathbb Q(\sqrt3)\) to \(\mathbb Q\)
is \((y_+^2-4)(y_-^2-4)=33\). Thus \(y_+^2-4\) is not a square in
\(\mathbb Q(\sqrt3)\), and \(\Lambda\) has degree four.
The bounds on the roots follow from
\(4+\sqrt3>5+1/5\) and \(5/3+3/5<4-\sqrt3<5/2\).
In particular \(\eta^2<4<\Lambda\), giving \(\alpha_h<1/2\).
The equations \(P\ell=\Lambda\ell\) and \(\sum_a\ell_a=1\) have a unique
solution, so the lengths lie in \(E\). Each translation is a difference
of sums of these lengths and also belongs to \(E\). Applying
\(\iota\) to the return translation \(\Lambda^{-k}\delta_a\) proves
\eqref{con:eigenheight}. Each word \(w(b)\) has at most 12 letters,
so each prefix of \(w^k(a)\) decomposes into at most 12 complete words
at each lower level. Summing their heights gives \eqref{con:wordoscillation}.
For a regular \(x\) with itinerary \(W\), the displacement
\(\mathcal{T}^jx-\mathcal{T}^ix\) is a sum of interval translations and hence belongs to
\(E\). Aperiodicity gives, for \(i<j\),
\begin{equation}
 p_j(W)-p_i(W)=\iota(\mathcal{T}^jx-\mathcal{T}^ix)\ne0 .\label{con:prefixinjective}
\end{equation}
The two largest eigenvalues of \(P^3\) in modulus have logarithms
\(3\log\Lambda\) and \(3\log\eta\). The discrepancy estimate for
exchanges of periodic type \cite[Theorem~2.2]{CF} therefore gives a
power \(n^{\alpha_h}\) times a polynomial in \(\log n\). This implies
\eqref{con:bvbound} for every \(\gamma>\alpha_h\).
\end{proof}

\subsection{The surface suspension}
Form the polygon whose upper and lower boundaries join \(0\) to \(1\)
by the vectors \(\ell_j+i(3-j)\), in increasing order of \(j\) above
\([0,1]\) and in reverse order below. Identify corresponding edges by
translation. The resulting surface has two vertices, five edges and one
face, hence genus two. The involution \(z\mapsto1-z\) exchanges the two
vertex classes (even and odd along the paths), so both cone angles
are \(4\pi\). The local coordinates \(z-z_0=w^2\) extend the complex
structure across the vertices. On the resulting Riemann surface
\(\Sigma\), the form \(dz\) has two simple zeros. Let \(\Omega\) be the
hyperbolic area form and \(\omega=\operatorname{Re}(dz)\). The vector field
\(X\) defined by \(\Omega(X,\cdot)=-\omega\) generates an analytic
area-preserving flow \(K_t\) with two nondegenerate saddles. The horizontal interval
\((0,1)\) is a transversal. Vertical paths from \(x\in I_a\setminus D\)
cross upper edge \(a\) and return via the lower copy to \(\mathcal{T}x\).
The lengths of these paths in the flat metric are \(2,5,6,5,2\), in the order of the
intervals \(I_a\). Since the flat speed of \(X\) is bounded, the return
time \(f(x)\) has a positive lower bound \(f_*\). Setting \(f=f_*\) at the
branch endpoints in \(I\) defines \(f\) measurably on all of \(I\), with
the return identities taken on regular orbits.
Off the saddle separatrices, which have area zero, the suspension has
area \(dx\,dt\), hence
\begin{equation}
 f\ge f_*,\qquad \bar f=\int_I f\,dx=\int_\Sigma\Omega,\qquad
 \mu_\Sigma=\Omega/\bar f .\label{con:basemeasure}
\end{equation}

For $C^{2+\varepsilon}$ observables, Fr\k{a}czek and Ulcigrai decompose
the return integral into logarithmic terms at the simple saddles and a
remainder that is absolutely continuous on each interval \cite[Theorem~6.1]{FU}.

\begin{lemma}[Return integrals near a saddle]\label{con:roof}
For \(u\in C^1(\Sigma)\), \(b_u(x)=\int_0^{f(x)}u(K_tx)\,dt\) is \(C^1\)
in the interior of each \(I_a\). Near either endpoint, with signed distance \(v\),
\begin{equation}
 |b_u|\le C\|u\|_{C^1}(1+|\log|v||),\qquad
 |b'_u|\le C\|u\|_{C^1}/|v| .\label{con:profilebounds}
\end{equation}
The roof satisfies \(f\asymp1+|\log|v||\) there and has all finite moments.
\end{lemma}
\begin{proof}
In a sector at a saddle, let \(z-z_0=v+iy=w^2\) and
\(\Omega=\rho(w)\,d\operatorname{Re}w\,d\operatorname{Im}w\). Along a
vertical orbit the time element is \(\rho(w)\,dy/(4|v+iy|)\).
The integral of \(|v+iy|^{-1}\) is \(O(1+|\log|v||)\), and the integral
of the absolute value of its \(v\)-derivative is \(O(1/|v|)\). The
\(v\)-derivative of \((u\rho)(w)\) is \(O(\|u\|_{C^1}|v+iy|^{-1/2})\).
Its contribution to the differentiated integral is therefore
\(O(\|u\|_{C^1}|v|^{-1/2})\). An endpoint on an edge \(y=cv\)
contributes \(O(\|u\|_{C^1}/|v|)\). Away from the saddles finitely many
regular flow boxes give a uniform \(C^1\) bound. At each endpoint of
\(I_a\) a vertical segment of length at least one starts or ends within
\(O(|v|)\) of a vertex. Integrating the time element out to a fixed radius
and using \(\inf\rho>0\) gives the lower bound for \(f\).
\end{proof}

\subsection{The height form}
We realise the heights \(h_a\) as integrals of a closed one-form between
successive returns of \(K_t\).
Each absolute homology class is represented by a cycle in the polygon
edges, so its \(\omega\)-period is an integral combination of the
\(\ell_a\) and belongs to \(E\).
Choose a smooth closed form representing the period homomorphism
\(\gamma\mapsto-\iota(\int_\gamma\omega)\). On a disc around the
transversal this form has a primitive. Multiplying the primitive by a
cutoff equal to one near the transversal and subtracting its differential
gives a representative \(\xi_0\) that vanishes there. A return path from
\(I_a\), closed by the horizontal segment on the transversal, has
\(\omega\)-period \(-\delta_a\). Thus the integral of \(\xi_0\) along the
return path is \(h_a\). The integral over any subarc of a return path
is uniformly bounded since \(\xi_0\) has a bounded primitive in each
saddle disc and the traversal time outside the discs is bounded. The harmonic
representative \(\xi=\xi_+\) is real analytic and satisfies
\(\xi=\xi_0+d\beta\). Its height cocycle \(H_t(x)=\int_0^t\xi(X)(K_vx)\,dv\)
satisfies, for each regular \(x\in I\) with itinerary \(W\),
\begin{equation}
 H_{S_jf(x)}(x)=p_j(W)+\beta(\mathcal{T}^jx)-\beta(x) .\label{con:heightreturn}
\end{equation}
The row vector \(h=(h_a)_a\) satisfies \(hP=\eta h\) by
\eqref{con:eigenheight}. Since \(P\ell=\Lambda\ell\) and \(\eta\ne\Lambda\),
we have \(h\ell=0\). Integrating \eqref{con:heightreturn} for \(j=1\)
over \(I\) therefore gives \(\mu_\Sigma(\xi(X))=h\ell/\bar f=0\).

For typical area-preserving flows on surfaces of higher genus, Forni
related the power deviations of ergodic integrals to the Lyapunov
exponents of the Kontsevich--Zorich cocycle \cite{Forni}. The deviation
spectrum extends to observables that can be nonzero at the saddles by
a result of Fr\k{a}czek and Ulcigrai \cite{FU24}. For our self-similar exchange, the
period matrix gives the exponent for $\xi$ directly.

\begin{lemma}[Uniform bounds on the height]\label{con:height}
Uniformly over \(x\in\Sigma\), \(t\ge0\) and \(u,v\in\mathbb R\),
\begin{align}
 \sup_{|s|\le t}|H_s(x)|&\le C(1+t)^{\alpha_h},\label{con:uniformheight}\\
 |H_{v+u}(x)-H_v(x)|&\le\min\{C(1+|u|)^{\alpha_h},\|\xi(X)\|_\infty|u|\}.
 \label{con:heightincrement}
\end{align}
The maximum height over all starting points satisfies
\begin{equation}
 \sup_{x\in\Sigma,\,0\le u\le t}|H_u(x)|\asymp t^{\alpha_h}
 \qquad(t\to\infty).
 \label{con:sharpheight}
\end{equation}
\end{lemma}
\begin{proof}
Consider any closed form whose integral up to the first return differs
by a bounded coboundary from a step function with values \(h_a'\)
satisfying \(h'(w(a))=\rho h_a'\). As above, the integrals along subarcs
of a return path are uniformly bounded. For a segment of \(n\) consecutive
letters, choose the first level \(k\) at which every word has length
greater than \(n\). The segment meets at most two level-\(k\) words.
At each successive subdivision, retain the words contained in the segment
and subdivide only those cut by its endpoints. This gives at most
\(2\max_a|w(a)|\) complete words at each level, and
\(k=\log_\Lambda n+O(1)\) by \eqref{con:wordlength}. Each \(w^j(a)\)
contributes \(\rho^j h'_a\) to the sum. The coboundary telescopes, and
the initial and final incomplete returns have bounded integrals. The
height along the orbit segment is therefore
\begin{equation}
 O\left(1+\sum_{j=0}^k|\rho|^j\right). \label{con:segmentdecomposition}
\end{equation}
This is bounded for \(|\rho|<1\) and \(O((1+n)^{\alpha_h})\) for
\(\rho=\eta\). In time \(t\) there are at most \(t/f_*\) complete returns.
The regular suspension orbits have full area and are dense, so continuity
in the initial point extends the estimate to the separatrices and saddles.
The cocycle identity and the bound on \(\xi(X)\) now give the second
estimate, for both signs of \(u\).

For the lower bound in \eqref{con:sharpheight}, fix a letter \(a\) with
\(h_a\ne0\), for instance \(a=1\) since \(\delta_1=1-\ell_1\ne0\).
Let \(J_k=\Lambda^{-k}I_a\) and \(q_k=|w^k(a)|\).
The tower levels \(\mathcal T^iJ_k\), \(0\le i<q_k\), are disjoint up to
endpoints, so \(\int_{J_k} S_{q_k}f\,dx\le\bar f\). Some regular
\(x_k\in J_k\) therefore has return time
\(t_k=S_{q_k}f(x_k)\le C_a\Lambda^k\), where \(C_a=2\bar f/\ell_a\).
By \eqref{con:heightreturn} and \eqref{con:eigenheight},
\(H_{t_k}(x_k)=\eta^k h_a+O(1)\). For large \(t\), take the largest
\(k\) for which \(C_a\Lambda^k\le t\). Then \(t_k\le t\) and
\(\eta^k\asymp t^{\alpha_h}\), as required.
\end{proof}

\section{The homogeneous extension}\label{con:homogeneous}

\subsection{The affine cocycle and the homogeneous fibre}
Let \(G=\mathrm{PSL}_2(\mathbb R)\) act on the upper half-plane with
base point \(o=i\). The displacement \(r(g)=d_{\mathbb H^2}(o,go)\)
defines a left-invariant pseudometric \(d(g,g')=r(g^{-1}g')\) on \(G\). For
\(u_v:z\mapsto z+v\) and \(a_h:z\mapsto e^h z\), the analytic affine
cocycle \(g_t(x)=u_{U_t(x)}a_{H_t(x)}\) is given by
\begin{equation}
 g_t(x)z=e^{H_t(x)}z+U_t(x),\qquad U_t(x)=\int_0^t e^{H_s(x)}\,ds .
 \label{con:affine}
\end{equation}
It satisfies \(g_{t+s}(x)=g_t(x)g_s(K_tx)\) by additivity of \(H\).
Along a fixed orbit, the distance formula in the upper half-plane gives
\begin{equation}
 2(\cosh d(g_s,g_t)-1)=
 e^{-H_s-H_t}\big[(U_t-U_s)^2+(e^{H_t}-e^{H_s})^2\big].
 \label{con:distance}
\end{equation}
In particular \(|H_t-H_s|\le d(g_s,g_t)\).

The cocycle acts on the unit tangent bundle of a hyperbolic surface with
a positive Laplace eigenvalue below \(1/4\). A corresponding eigenfunction
gives positive limiting variance in the central limit theorem and has a
different normalisation for its ergodic integrals when the height is
bounded.
To construct such a surface \(L=\Gamma\backslash\mathbb H^2\),
take a hyperbolic pair of pants with boundary lengths \(1,1,\ell_0\),
where \(\ell_0=1/10\). Glue the two boundary geodesics of length one
with zero twist to form a one-holed torus, then double the torus across
its boundary.
The resulting surface has genus two and area \(4\pi\). By the collar
lemma, the separating geodesic of length \(\ell_0\) has an embedded
collar of half-width \(\operatorname{arsinh}(1/\sinh(\ell_0/2))>1\).
In collar coordinates, with signed distance \(r\) and parameter \(u\)
of period one along the geodesic, the area element is
\(\ell_0\cosh r\,dr\,du\) \cite[Lemma~2.2]{ParlierPetit}. Consider the test function equal to \(r\) for
\(|r|\le1\) and to the corresponding constant \(\pm1\) on either
side. It is Lipschitz and odd under reflection across the geodesic,
so has mean zero. Its energy is \(2\ell_0\sinh 1\), and its squared
\(L^2\) norm is at least the area \(4\pi-2\ell_0\sinh 1\) outside
this strip. The Rayleigh quotient therefore gives
\[
 0<\lambda_1(L)\le\frac{2\ell_0\sinh 1}{4\pi-2\ell_0\sinh 1}<\frac14.
\]
There is a unique \(s\in(1/2,1)\) such that \(\lambda_1(L)=s(1-s)\).
Fix a nonzero real eigenfunction for this eigenvalue and denote its
lift to \(N=T^1L=\Gamma\backslash G\) by \(b\). The invariant
probability measure on \(N\) induced by Haar measure is denoted by \(m_N\).

Right translation by \(g_t(x)\) on \(N\) gives the five-dimensional
extension of \(K_t\).

\subsection{The auxiliary flow and its global section}
A character of \(\Gamma\) defines the circle extension of the fibre in
which we realise the discrete-time example as a return map. The distance
of each power of this character from the trivial character controls the
rate of mixing on the corresponding Fourier mode. Fix a surjective
homomorphism \(\chi:\Gamma\twoheadrightarrow\mathbb Z\) and a badly
approximable number \(\theta\), for instance \(\sqrt2\). Then
\begin{equation}
 \|\ell\theta\|_{\mathbb R/\mathbb Z}\ge b_\theta(1+|\ell|)^{-1}
 \quad(\ell\in\mathbb Z\setminus\{0\}). \label{con:diophantine}
\end{equation}
For \(\mathbb T=\mathbb R/\mathbb Z\), let \(Y\) be the left quotient of
\(G\times\mathbb T\) by the graph of \(\theta\chi\bmod1\). Its Haar
probability \(m_Y\) is invariant under the commuting right actions of
\(G\) and the central rotations \(\mathcal R_v\), given by addition of
\(v\) in the circle coordinate of \(G\times\mathbb T\).

For a constant circle speed \(\Omega_0\) to be chosen below, define
analytic flows on \(M=\Sigma\times Y\) and its factor \(S=\Sigma\times N\) by
\begin{equation}
 F_t(x,y)=(K_tx,yg_t(x)\mathcal R_{\Omega_0 t}),\qquad
 \Psi_t(x,\Gamma g)=(K_tx,\Gamma g g_t(x)).
 \label{con:flow}
\end{equation}
They preserve the product probabilities \(\mu=\mu_\Sigma\otimes m_Y\)
and \(m_S=\mu_\Sigma\otimes m_N\), respectively. The generator \(V\)
of \(\Psi\) is \(X+\xi(X)A+U\), in the notation of the introduction.
Let \(\omega_\chi\) be the harmonic form on \(L\) with periods \(\chi\)
and \(P_\chi\) a primitive of its lift to \(\mathbb H^2\). With
\(\widehat P(g)=\theta P_\chi(go)\), the circle coordinate
\begin{equation}
 p([g,v])=v-\widehat P(g)\pmod1
 \label{con:circlecoordinate}
\end{equation}
is well defined by equivariance. It gives an analytic trivialisation
\(Y\simeq N\times\mathbb T\) in which \(\mu=m_S\,dp\).
In these coordinates \(F_t\) has generator
\(V+k_\circ\partial_p\), where
\begin{equation}
 k_\circ(x,\Gamma g)=\Omega_0-\left.\partial_t\widehat P(g g_t(x))\right|_{t=0}.
 \label{con:clock}
\end{equation}
The derivative defines a continuous function on the compact manifold \(S\).
We can therefore choose \(\Omega_0\) so that \(1\le k_\circ\le C_\circ\).

\begin{proposition}[Global section]\label{con:globalsection}
The level set \(p=0\) is a closed analytic section with analytic return
time \(C_\circ^{-1}\le r_S\le1\). Its return map \(Q\) is the time-one map
of \(W=V/k_\circ\). The transverse probability measure \(\nu\) is invariant
under the flow of \(W\). It and the mean return time satisfy
\begin{equation}
 \nu=\nu_{k_\circ}=k_\circ\,m_S/m_S(k_\circ),\qquad \nu(r_S)=m_S(k_\circ)^{-1}.
 \label{con:sectionmeasure}
\end{equation}
\end{proposition}
\begin{proof}
The return time solves \(\int_0^{r_S}k_\circ(\Psi_t z)\,dt=1\). Since
\(1\le k_\circ\le C_\circ\), the stated bounds follow, and the analytic
implicit function theorem gives analytic dependence on \(z\). With the
lift of \(p\) as time parameter, the projection to \(S\) has velocity
\(V/k_\circ\). The first return to the section occurs when \(p=1\).
The flux through the section
is \(k_\circ\,m_S\), which is invariant under \(W\) because the flow of
\(V\) preserves \(m_S\). Integrating the identity
\(r_S=\int_0^1(1/k_\circ)\circ\Phi^W_v\,dv\) against the normalised
measure \(\nu\) gives the mean return time.
\end{proof}

\subsection{Translation estimates and entropy}
In a fixed left-invariant frame, the Cartan decomposition bounds the
distortion of a fibre translation in terms of its hyperbolic displacement.
For the fibre derivatives and the entropy estimate we use
\begin{equation}
 \|\operatorname{Ad}(g^{-1})\|\lesssim e^{r(g)},\qquad
 \|B(\cdot\,g\mathcal R_v)\|_{C^a}\le C_a e^{a r(g)}\|B\|_{C^a}.
 \label{con:translationnorm}
\end{equation}

\begin{lemma}[Translations before the first return]\label{con:passagenorm}
For regular \(x\) and \(0\le s\le f(x)\),
\(|H_s|\lesssim1\), \(|U_s|\lesssim f(x)\), and
\(r(g_s)\le C+2\log(1+f(x))\), uniformly in \(x\) and \(s\). Right
translation by \(g_s\) thus has operator norm at most \(C(1+f(x))^2\)
on \(C^1\) of the fibre.
\end{lemma}
\begin{proof}
The height is uniformly bounded up to the first return. The estimates
for \(U_s\), \(r(g_s)\) and the translation operator now follow from
\eqref{con:affine}, \eqref{con:distance} and \eqref{con:translationnorm},
respectively.
\end{proof}

\begin{proposition}[Zero entropy]\label{con:entropy}\label{con:fibreentropy}
Over a compact base whose time-one map has zero topological entropy,
a continuous skew-product flow by right \(G\)-translations on \(N\) or \(Y\)
(with arbitrary central rotations on \(Y\)) has zero topological entropy
if \(\sup_{x,\,0\le s\le t}r(g_s(x))=o(t)\).
For the affine cocycle it suffices that
\(M(t)=\sup_{x,\,0\le s\le t}|H_s(x)|=o(t)\).
In particular \(F_1,\Psi_1,Q=\Phi^W_1\) have zero topological entropy.
\end{proposition}
\begin{proof}
With a left-invariant frame \eqref{con:translationnorm} gives a common
Lipschitz bound \(L_n=e^{o(n)}\) for all fibre maps at times \(0,\ldots,n-1\).
An \(\varepsilon/(2L_n)\)-net of size \(O_\varepsilon(L_n^{\dim(\mathrm{fibre})})\)
spans each fibre in the orbit metric. Thus every fibre has zero entropy.
By Bowen's factor inequality \cite[Theorem~17]{Bowen}, the entropy of
the extension is bounded by the base entropy plus the supremum of the
fibre entropies. In the affine case \(U_s\le te^{M(t)}\) for
\(0\le s\le t\), so \eqref{con:distance} gives
\(r(g_s)\lesssim1+\log(1+t)+M(t)\). For \(F\) and its factor \(\Psi\)
the required estimate follows from \eqref{con:uniformheight}, and the
base is a surface flow, so has zero entropy \cite{Young}.
Any ergodic \(Q\)-invariant probability measure \(\zeta\) induces
an \(F\)-invariant suspension measure \(\tilde\zeta\) with roof \(r_S\).
Hence \(h_\zeta(Q)=
\zeta(r_S)h_{\tilde\zeta}(F_1)=0\) by Abramov's formula \cite{Abramov}.
The variational principle gives \(h_{\rm top}(Q)=0\).
\end{proof}

\section{Prefix sums and close returns of the affine cocycle}\label{con:occupationsection}

\subsection{Prefix sums near their maximum}
When the return positions \(g_s o\) and \(g_t o\) are close in
\(\mathbb H^2\), the horizontal displacement \(\int_s^t e^{H_v}\,dv\)
forces \(H_s\) and \(H_t\) to lie near the maximum of \(H_v\) on \([s,t]\).
For the correlation estimates, \eqref{con:heightreturn} thus reduces
the count of close returns to a count of prefix sums near the maximum
within each return word.

\begin{lemma}[Number of prefix sums near the maximum]\label{con:nearmax}
For a substitution \(\sigma\) on a finite alphabet \(\mathcal A\),
let \(M=\max_a|\sigma(a)|\ge2\) and assume its words are nonempty.
Assign a real height \(h_a\) to each letter \(a\), and extend \(h\)
additively to words. Suppose \(h(\sigma(a))=\eta h_a\), \(\eta>1\),
and suppose that the prefix sums at the letter positions of
each word \(\sigma^k(a)\) take any given value at most \(J\) times.
Let \(N_L(W)\) count positions \(0\le i<|W|\)
with \(p_i(W)\ge\max_{0\le j<|W|}p_j(W)-L\), \(L\ge0\).
Then, for \(\kappa=\log_\eta M\),
\begin{equation}
 N_L(\sigma^k(a))\le C(1+L)^\kappa .\label{con:nearmaxcomplete}
\end{equation}
Suppose an itinerary has a sequence of nested partitions into the
words \(\sigma^k(a)\) obtained by iterating the substitution, with
\(|\sigma^k(a)|\asymp\Lambda^k\) for some \(\Lambda>1\).
Then each segment \(W\) of \(n\) letters satisfies
\begin{equation}
 N_L(W)\le C(1+L)^\kappa\log(2+n) .\label{con:nearmaxsegment}
\end{equation}
In this case both bounds also hold with \(\kappa=\log_\eta\Lambda\).
The constants are uniform when \(h\) is replaced by \(a_0h\) with \(0<a_*\le |a_0|\le a^*\).
In our exchange \(J=1\) by \eqref{con:prefixinjective}.
\end{lemma}

\begin{proof}
For \(\sigma(a)=a_1\cdots a_l\), let \(d_{aj}=\sum_{i<j}h_{a_i}\).
The maximum prefix sums in the words \(\sigma^k(a)\), divided by
\(\eta^k\), form the \(k\)th iterate of the zero vector under the map
\(c\mapsto(\eta^{-1}\max_j(d_{aj}+c_{a_j}))_{a\in\mathcal A}\).
This is a contraction with constant \(\eta^{-1}\) in the supremum norm.
If \(c\) is its fixed point, the maximum in \(\sigma^k(a)\) consequently
differs from \(\eta^k c_a\) by at most \(\|c\|_\infty\).
To each edge \(a\to a_j\) of the substitution graph assign the weight
\(e_{aj}=\eta c_a-d_{aj}-c_{a_j}\ge0\). A position \(i\) in \(\sigma^k(a)\)
determines a path of length \(k\) by successively selecting the subword
containing \(i\). If \(e_1,\ldots,e_k\) are its edge weights and \(b\)
its final letter, summation along the path gives
\begin{equation}
 \eta^k c_a-p_i=\sum_{j=1}^k\eta^{k-j}e_j+c_b .\label{con:defectidentity}
\end{equation}
Successive substitutions also locate prefixes of minimum height, as in
the argument of Bressaud, Hubert and Maass \cite[Section~3.2]{BHM}. For a position
counted by \(N_L\), the sum in \eqref{con:defectidentity} is at most
\(L+2\|c\|_\infty\). Since there are only finitely many edge weights,
the positive ones, if any, have a positive minimum. Thus all positive
weights occur among the final \(t\le C+\log_\eta(1+L)\) edges. At depth
\(m\), paths with all weights zero and final letter \(b\) have height
\(\eta^m c_a-c_b\), hence there are at most \(J|\mathcal A|\) such paths
in total. Each has at most \(\max_b|\sigma^t(b)|\) continuations,
bounded by \(M^t\) or by \(C\Lambda^t\) under the length hypothesis.
This gives \eqref{con:nearmaxcomplete}. For a segment of \(n\) letters,
the decomposition used in \eqref{con:segmentdecomposition} contains
\(O(\log(2+n))\) complete words. Every prefix sum counted by \(N_L\)
is within \(L\) of the maximum in the complete word containing its
position, which gives \eqref{con:nearmaxsegment}. For the rescaled
heights \(a_0h\), apply the argument to \(h\) or \(-h\) with
\(L/|a_0|\) in place of \(L\).
\end{proof}

For the five-interval exchange the longest return word has length
\(M=12\), whereas the lengths at level \(k\) grow as \(\Lambda^k\).
The two bounds in Lemma~\ref{con:nearmax} thus give the counting exponents
\begin{equation}
 \kappa_0=\log_\eta 12<39/8,\qquad \kappa_*=\log_\eta\Lambda<7/2 .
 \label{con:exponents}
\end{equation}
Indeed, \(\eta>5/3\), \(12^8\,3^{39}<5^{39}\), and
\(\Lambda<4+\sqrt3<23/4<(5/3)^{7/2}\). The sharper exponent
\(\kappa_*\) is used in the scalar central limit theorem for \(C^5\) observables.

\subsection{Close returns of the affine cocycle}
Let \(\widehat f\ge f_*>0\) be a measurable roof function, finite almost
everywhere, and let \(\widehat H\) be a measurable real additive cocycle
on the suspension, continuous in time. Define \(\widehat g\) from
\(\widehat H\) by \eqref{con:affine}. Its values at the returns are
\(G_j(x)=\widehat g_{S_j\widehat f(x)}(x)\), \(j\in\mathbb Z\), where
we identify \(x\in I\) with \((x,0)\) in the suspension.
Suppose that on an invariant full-measure set of
regular orbits
\begin{align}
 \widehat H_{\widehat f(x)}(x)&=a_0h_b+\beta_*(\mathcal{T}x)-\beta_*(x)
 \quad(x\in I_b),\label{con:uniformreturn}\\
 0<a_*&\le|a_0|\le a^*,\qquad |\beta_*(x)|\le B_*
 \quad(x\text{ on these regular orbits in }I),
 \label{con:uniformamplitude}\\
 |\widehat H_{v+u}(z)-\widehat H_v(z)|&\le B_*
 \quad(z\text{ on these orbits},\ v\in\mathbb R,\ |u|\le f_*/2).
 \label{con:uniformmodulus}
\end{align}
Equations \eqref{con:heightreturn} and \eqref{con:heightincrement} verify
these assumptions for the example of Section~\ref{con:construction}.
With the exchange \(\mathcal T\) fixed, the constants are uniform over
roofs and heights satisfying
\eqref{con:uniformreturn}--\eqref{con:uniformmodulus} with the same
bounds. This lets us vary the closed form in Section~\ref{bnd:section}
and induce on a smaller interval in Appendix~\ref{var:section}.
The exponent \(\kappa\) may be either \(\kappa_0\)
or \(\kappa_*\) from \eqref{con:exponents}. A level-\(k\) block is one
complete visit through a tower with base \(\Lambda^{-k}I_a\), whose
itinerary is \(w^k(a)\).

\begin{proposition}[Close returns]\label{con:occupation}
On every regular orbit satisfying
\eqref{con:uniformreturn}--\eqref{con:uniformmodulus}, for \(n\ge1\)
and \(R\ge0\), every radius-\(R\) ball in \((G,d)\) contains at most
\begin{equation}
 C(1+R)^\kappa\log(2+n) \label{con:ballcount}
\end{equation}
of \(G_0(x),\ldots,G_{n-1}(x)\), with multiplicities. For pairs
\((x,j)\) with \(j>0\) and \(r(G_j(x))\le R\), let \(E_k(R)\) consist
of those for which \(k\) is the first level at which the positions
\(0,j\) of the itinerary of \(x\) lie in the same block. These sets
partition the pairs up to a null set. Let \(E_k=E_k(R)\) and
\(D_k=C(1+R)^\kappa(1+k)\). For \(|E|=(dx\otimes\#)(E)\), where
\(\#\) is counting measure, we have
\begin{align}
 j&\le C\Lambda^k\quad((x,j)\in E_k),\qquad |E_k|\le C D_k^2(\eta/\Lambda)^k,
 \label{con:commonlevel}\\
 \#\{j:(x,j)\in E_k\},\ \#\{j:(\mathcal{T}^{-j}z,j)\in E_k\}&\le D_k
 \quad\text{for almost all }x,z . \label{con:rowdegree}
\end{align}
\end{proposition}

\begin{proof}
For returns at times \(s<t\), let \(M=\max_{[s,t]}\widehat H\).
Since \(t-s\ge f_*\), an interval of length \(f_*/2\) adjoining a
maximizer has height at least \(M-B_*\). Thus
\(\widehat U_t-\widehat U_s\ge(f_*/2)e^{M-B_*}\). If the endpoints
are at distance at most \(R\), then \eqref{con:distance} gives
\(2M-\widehat H_s-\widehat H_t\le R+C\). Each endpoint height is
therefore within \(R+C\) of \(M\). The same estimate holds for the
prefix sums of \(a_0h\), after increasing \(C\) by the bound on the
coboundary in \eqref{con:uniformreturn}. For visits to a ball of
radius \(R\), the first and last positions are at distance at most
\(2R\), and each height differs from that at the first visit by at most
\(2R\). Thus the corresponding prefix sums are all within \(C(1+R)\) of
their maximum between the two visits. Applying
\eqref{con:nearmaxsegment} to count all but the last visit and adding
that visit gives \eqref{con:ballcount}.

For fixed \(j\), if positions \(0,j\) lie in different level-\(k\)
blocks, then the orbit visits \([0,\Lambda^{-k})\) within \(j\) steps.
The set of such initial points has measure at most \(j\Lambda^{-k}\),
which tends to zero. Thus almost every \(x\) has a first common level
for every \(j\). At that level the two positions \(u<v\) in \(w^k(b)\)
belong to different level-\((k-1)\) words, so \(v-u\le C\Lambda^k\).
Fix these two words and the integer \(h\) such that
\(a_0p_u(w^k(b))\in[h,h+1)\). By \eqref{con:wordoscillation} there are
only \(O(\eta^k)\) choices of \(h\). All intervening heights are at most
\(h+C(1+R)\), and both endpoint heights are at least \(h-C(1+R)\).
Thus \(u\) belongs to the longest suffix of the first word on which
the heights stay below the upper bound. Likewise \(v\) belongs to the
corresponding prefix of the second word. These two segments depend
only on the chosen words and on \(h\). In each segment
\eqref{con:nearmaxsegment} gives at most \(D_k\) possible positions.
Each pair determines both \(j\) and the tower level containing \(x\),
which has measure \(\Lambda^{-k}\ell_b\). Summing over the intervals
\([h,h+1)\) and the bounded number of choices of words gives
\eqref{con:commonlevel}.

For fixed \(x\), the first bound in \eqref{con:rowdegree} follows by
applying \eqref{con:ballcount} to \(N+1\) returns, where
\(N=\lceil C\Lambda^k\rceil\). For fixed \(z\), use
\(G_j(\mathcal{T}^{-j}z)^{-1}=G_{-j}(z)\) and \(r(g^{-1})=r(g)\).
Left translation by \(G_{-N}(z)^{-1}\) sends these elements to
\(G_{N-j}(\mathcal{T}^{-N}z)\) and preserves the radius of the ball,
so the same bound holds for fixed \(z\).
\end{proof}

\subsection{Weighted return estimates}
Near a saddle the return time, and hence the integral of an observable
between returns, can be large. The mass and marginal bounds in
Proposition~\ref{con:occupation} allow a weight at each endpoint when
estimating correlations of these integrals. Let $\mathcal T$ be an
invertible ergodic probability-preserving map on $(I,dx)$ and
$G_j$ a group cocycle with $r(g)=d(e,g)$ for a left-invariant pseudometric
$d$. For each $R\ge0$, suppose the pairs $(x,j)$ with $j>0$ and
$r(G_j(x))\le R$ partition measurably into sets $E_k(R)$, up to a null
set. Consider the image of $(dx\otimes\#)|_{E_k(R)}$ under
$(x,j)\mapsto(x,\mathcal{T}^jx)$. Assume that its mass $|E_k(R)|$
satisfies the following bound and that both marginal densities with
respect to $dx$ are at most $D_k(R)$, where
\begin{equation}\label{stat:edges}
 |E_k(R)|\le C(1+R)^{2\kappa}(1+k)^2\rho^k,\qquad
 D_k(R)=C(1+R)^{\kappa}(1+k),\quad 0<\rho<1,\quad\kappa>0 .
\end{equation}

\begin{lemma}[Weighted sums over returns]\label{stat:potential}
Under \eqref{stat:edges}, for $p\ge1$, $q>2p$, nonnegative $w\in L^q(I)$ and
$0<\epsilon\le1$, the function $V_{w,\epsilon}(x)=w(x)\sum_{j\in\Z}
w(\mathcal{T}^jx)e^{-\epsilon r(G_j(x))}$ satisfies
\begin{equation}
 \|V_{w,\epsilon}\|_p\le C_{p,q}(1+\epsilon^{-1})^{\kappa(1+1/p-2/q)}\|w\|_q^2 .
 \label{stat:potential-bound}
\end{equation}
\end{lemma}

\begin{proof}
For $E=E_k(R)$, let $F_E(x)=w(x)\sum_{j:(x,j)\in E}w(\mathcal{T}^jx)$ and $D=D_k(R)$.
At most $D$ indices occur in the sum for almost every $x$, so
$\|F_E\|_p^p\le D^{p-1}\int_E|w(x)w(\mathcal{T}^jx)|^p$.
Cauchy--Schwarz with the two marginal bounds gives
$\int_E|w(x)w(\mathcal{T}^jx)|^{q/2}\le D\|w\|_q^q$. Thus
$\|F_E\|_p\le D^{1-1/p+2/q}|E|^{1/p-2/q}\|w\|_q^2$.
By \eqref{stat:edges} the resulting series in $k$ converges, since
$1/p-2/q>0$, and the power of $1+R$ is $\kappa(1+1/p-2/q)$.
Interchanging the two endpoints interchanges the marginals and preserves
the radius since $G_{-j}(\mathcal{T}^jx)=G_j(x)^{-1}$. This gives
the same bound for negative lags, and $j=0$ contributes $\|w^2\|_p$.
Thus we have the asserted estimate with $\mathbf1_{[0,R]}$ in place
of the exponential and $1+R$ in place of $1+\epsilon^{-1}$. Integrating this bound against
$\epsilon e^{-\epsilon R}\,dR$ and applying Minkowski's inequality
gives \eqref{stat:potential-bound}.
\end{proof}

\begin{proposition}[Weighted return estimates]\label{con:uniformoccupation}
For the return cocycle of Proposition~\ref{con:occupation}, define
\(\mathcal O_w(K)=\sum_{j\ge0}\int_I |w(x)w(\mathcal{T}^j x)|K(r(G_j(x)))\,dx\).
For \(q>2\), \(w\in L^q(I)\), \(\beta_q=2\kappa(1-1/q)\),
\(R\ge0\) and \(0<\epsilon\le1\),
\begin{align}
 \mathcal O_w(\mathbf1_{[0,R]})&\le C_q(1+R)^{\beta_q}\|w\|_q^2,
 \label{con:Lqoccupation}\\
 \mathcal O_w(e^{-\epsilon\,\cdot})&\le
 C_q(1+\epsilon^{-1})^{\beta_q}\|w\|_q^2 .\label{con:Lqpotential}
\end{align}
In particular \(q=3\) gives exponent \(4\kappa/3\), and one may replace
\(\|w\|_3^2\) by \(\|w\|_6^2\) on the right. For the original roof \(f\) this permits
\(w=(1+f)^b\) for every fixed \(b\ge0\).
\end{proposition}
\begin{proof}
Apply Lemma~\ref{stat:potential} and its radius bound with $p=1$, $w$
replaced by $|w|$, and $\rho=\eta/\Lambda$ as in \eqref{con:commonlevel}.
Since $|I|=1$, $\|w\|_3\le\|w\|_6$. By Lemma~\ref{con:roof}
the roof function has moments of every finite order.
\end{proof}

The close-return and weighted return estimates extend by the same argument
to any fixed self-similar exchange with tower bases
\(\Lambda^{-k}I_a\), word lengths \(\asymp\Lambda^k\) and the hypotheses
of Lemma~\ref{con:nearmax} with \(\eta<\Lambda\), provided the roof
is bounded below by \(f_*>0\) and the height satisfies
\eqref{con:uniformreturn}--\eqref{con:uniformmodulus}. The constants
may depend on the substitution.

\section{Mixing in the homogeneous fibre}\label{con:mixingsection}

To turn the return counts of Section~\ref{con:occupationsection} into
summable correlation estimates, we bound the decay on each Fourier
mode of the central circle. For higher moments we prove mixing of all
orders for observables with finitely many such modes.

Let \(\pi(g)B(y)=B(yg)\). The \(\ell\)th Fourier coefficient is
\[
 B_\ell(y)=\int_0^1 B(y\mathcal R_v)e^{-2\pi i\ell v}\,dv,\qquad \ell\in\Z .
\]
Thus \(B_\ell(y\mathcal R_v)=e^{2\pi i\ell v}B_\ell(y)\). These orthogonal
projections in \(L^2(m_Y)\) commute with the \(G\)-action and with
differentiation along the frame. Each has norm at most one on \(C^a\).
If two functions have Fourier support in \([-J,J]\) and \([-J',J']\),
their product has Fourier support in \([-J-J',J+J']\).
For \(K=\operatorname{Stab}_G(o)\), let \(D_K\) be the generator of
rotations and \(S_K(v)=\|v\|_2+\|D_Kv\|_2\), with norms in \(L^2(m_Y)\).

\begin{proposition}[Decay of matrix coefficients]\label{con:modegap}
Let \(v,w\in L^2(m_Y)\) have central weight \(\ell\) and finite
\(S_K\) norms. If \(\ell=0\), suppose both have mean zero. Then for \(g\in G\),
\begin{equation}
 |\langle\pi(g)v,w\rangle|
 \le C e^{-c r(g)/(1+|\ell|)^2} S_K(v)S_K(w).
 \label{con:matrixcoefficient}
\end{equation}
The constants are independent of \(\ell\).
\end{proposition}
\begin{proof}
In weight \(\ell\) the \(K\)-fixed vectors are sections on \(L\) with
character \(\gamma\mapsto e^{-2\pi i\ell\theta\chi(\gamma)}\). For
\(t\in[-1/2,1/2]\) representing \(\ell\theta\bmod1\), the gauge
\(e^{2\pi itP_\chi}\) identifies their derivative with \(d_t=d-2\pi it\omega_\chi\).
With normalised area,
\begin{equation}
 \lambda_0(t)=\inf_{\|u\|_2=1}\|d_tu\|_2^2\asymp t^2 .
 \label{con:magneticgap}
\end{equation}
The constant function \(1\) gives the upper bound. If the lower bound
failed, there would exist \(t_n\ne0\) and unit vectors \(u_n\) with
\(\|d_{t_n}u_n\|_2=o(|t_n|)\). Since \((u_n)\) is bounded in \(H^1\),
we can choose a subsequence along which \(t_n\to t\) and \(u_n\)
converges strongly in \(L^2\) and weakly in \(H^1\) to a function
\(u\) with \(\|u\|_2=1\) and \(d_tu=0\).
Since \(\chi\) is surjective, a nonzero parallel section requires \(t=0\).
Thus \(u\) is constant. On the other hand, pairing \(d_{t_n}u_n/t_n\)
with the coclosed form \(\omega_\chi\) and taking the limit gives
\(\int_L u|\omega_\chi|^2=0\), a contradiction.
Since nonzero multiples of \(\theta\) approach zero modulo one, the
spectral gaps of the different weights have infimum zero.

Every nontrivial irreducible non-tempered representation of \(G\) belongs
to the spherical complementary series. Its \(K\)-fixed vectors have
Casimir eigenvalue \(s(1-s)\), \(1/2<s<1\). In each weight \(\ell\ne0\)
there are no invariant vectors, and \eqref{con:diophantine} and
\eqref{con:magneticgap} give \(1-s\ge s(1-s)\gtrsim(1+|\ell|)^{-2}\).
In weight zero the same bound follows from the first positive eigenvalue
of the surface Laplacian. Choose \(q_\ell\in\mathbb N\),
\(q_\ell\lesssim(1+|\ell|)^2\), so that
\(q_\ell(1-s)>1/2\) for every complementary-series constituent in this
weight. For fixed \(K\)-types the matrix coefficients are
\(O((1+r)e^{-(1-s)r})\), and the density in the Cartan integration
formula is \(O(e^r)\). Thus the \(q_\ell\)-fold tensor power of each
constituent has a dense subspace whose matrix coefficients belong to
every \(L^{2+\epsilon}\). It follows that the tensor power is tempered
\cite[Theorem~1]{CHH}.

For unit vectors \(v,w\) of pure \(K\)-type in a constituent \(\pi_s\),
the vectors \(v^{\otimes q_\ell}\) and \(w^{\otimes q_\ell}\) each span a
\(K\)-invariant line. The tensor-power argument of
\cite[proof of Theorem~3.2]{NRW}, together with \cite[Theorem~2]{CHH} and
\(\Xi(g)\le C(1+r)e^{-r/2}\), gives for \(r=r(g)\)
\begin{equation}
 |\langle\pi_s(g)v,w\rangle|\le\Xi(g)^{1/q_\ell}
 \le C_0 e^{-r/(4q_\ell)} .\label{con:uniformtensorconstant}
\end{equation}
For tempered constituents the same estimate holds with \(q=1\).
The Cauchy--Schwarz inequality bounds the integral of the products of
the two norms in the direct integral decomposition. To sum over the
\(K\)-types, we use \(\sum_j\|v_j\|_2\le(\sum_j(1+j^2)^{-1})^{1/2}
(\sum_j(1+j^2)\|v_j\|_2^2)^{1/2}\le C S_K(v)\), and similarly for \(w\).
\end{proof}

\begin{proposition}[Multiple mixing for finite Fourier sums]\label{con:bandmix}
Let \(k\ge2\) and suppose that \(B_1,\ldots,B_k\in C^1(Y;\mathbb C)\)
have central Fourier support in \([-J,J]\), \(J\ge0\). Let \(b_J=1+J\),
\(A_k=2(k-1)\) and \(\Delta=\min_{i\ne j}d(g_i,g_j)\) for
\(g_1,\ldots,g_k\in G\). Then
\begin{equation}
 \left|\int_Y\prod_{j=1}^k B_j(yg_j)\,dm_Y-\prod_{j=1}^k m_Y(B_j)\right|
 \le C_k b_J^{A_k}e^{-c_k b_J^{-A_k}\Delta}\prod_{j=1}^k\|B_j\|_{C^1}.
 \label{con:bandmixbound}
\end{equation}
The estimate is uniform in the \(g_i\) and also holds after independent
central rotations of the \(B_i\).
\end{proposition}
\begin{proof}
For \(k=2\), Haar invariance reduces the two group elements to \(e\) and
\(g_1^{-1}g_2\). After subtraction of the means, only pairs of opposite
Fourier modes contribute to the integral. Conjugating one factor allows
us to apply \eqref{con:matrixcoefficient} to each of the at most \(2J+1\)
pairs. Suppose the proposition holds at all lower orders for every
\(J\). When we expand each \(B_j\) as its mean plus a mean-zero function,
the induction hypothesis bounds every term with fewer than \(k\)
mean-zero factors. By homogeneity it remains to treat the case \(m_Y(B_j)=0\)
and \(\|B_j\|_{C^1}\le1\) for every \(j\).

Let \(q=e^\Delta\) and \(Q=\exp(\max d(g_i,g_j))\). The bound is
immediate if \(q\le2\). Otherwise, relabel the points so that
\(d(g_1,g_k)=\log Q\).
For the shearing argument of \cite[Sections~2.5--2.6]{BEG}, choose a
unit nilpotent \(Z\) in a root direction that the Cartan decomposition
expands by \(Q\) in the Hilbert--Schmidt norm, so that
\(\|\operatorname{Ad}(g_1^{-1}g_k)Z\|=Q\). Set \(Z_i=Q^{-1}\operatorname{Ad}(g_i^{-1}g_k)Z\)
and \(h_i(u)=1+uZ_i\). The joint law of \(x_i=yg_i\) is invariant under
\(x_i\mapsto x_i h_i(u)\) by the common right translation of \(y\) by
\(g_k(1+uZ/Q)g_k^{-1}\). All speeds \(\|Z_i\|\) are at most one, with
\(\|Z_1\|=1\) and \(\|Z_k\|=Q^{-1}\le q^{-1}\).

In the average of the joint moment over \(0\le u\le T\), replacing
\(B_k(x_kh_k(u))\) by \(B_k(x_k)\) introduces an error \(O(T/q)\).
For \(\Phi=T^{-1}\int_0^T\prod_{i<k}B_i(x_i h_i(u))\,du\), the
Cauchy--Schwarz inequality reduces the remaining estimate to a bound
on \(\|\Phi\|_{L^2(\lambda)}\), where \(\lambda\) is the joint law of
the first \(k-1\) coordinates. Expanding the square gives, for each
\(i<k\), a product of two translates of \(B_i\), one conjugated.
This product has Fourier support in \([-2J,2J]\) and \(C^1\) norm
\(O((1+T)^2)\), since both translates are bounded by one and
\(\operatorname{Ad}((1+uZ_i)^{\pm1})\) grows at most quadratically in \(u\).
Applying the induction hypothesis to these products at \(g_1,\ldots,g_{k-1}\)
gives, with \(A=2(k-2)\),
\begin{equation}
 \left|\int|\Phi|^2\,d(\lambda-m_Y^{\otimes(k-1)})\right|
 \le C_k b_J^A q^{-c'_k b_J^{-A}}(1+T)^{2(k-1)}.
 \label{con:productreplacement}
\end{equation}
Under product measure the integrand of the double time average factors
into correlations of modulus at most one. The unit speed of the first
shear gives \(2\cosh r(h_1(t))=\|1+tZ_1\|_{\rm HS}^2=2+t^2\).
Since \(B_1\) is centred, the two-point correlation estimate gives the bound
\(Cb_J^2(1+|u-v|)^{-a}\), \(a=c_0 b_J^{-2}\le1/2\). Integrating in
\(|u-v|\) gives, uniformly since \(1/(1-a)\le2\),
\begin{equation}
 \int|\Phi|^2\,dm_Y^{\otimes(k-1)}\le C b_J^2 T^{-a}
 \quad(T\ge1).\label{con:productvariance}
\end{equation}
Take \(T=q^{d b_J^{-A}}\) with \(0<d<\min(1/2,c'_k/(4k))\).
With this choice the right-hand side of \eqref{con:productreplacement}
is at most \(C_k b_J^A q^{-c'_k b_J^{-A}/2}\). Taking square roots
in \eqref{con:productreplacement} and \eqref{con:productvariance} and
adding the error \(O(T/q)\) gives \eqref{con:bandmixbound}, since
\(A_k=A+2\). Central rotations preserve Fourier support, means and
\(C^1\) norms.
\end{proof}

\section{An invariance principle for the return map}\label{stat:probability}

Conditioning on the initial base point \(x\) fixes the sequence of fibre
translations. For a return map with the estimates below, multiple mixing
controls the conditional correlations and the weighted return estimate
makes them summable over all return times.

\subsection{Hypotheses and statement}\label{stat:contract}

Let \(\mathcal T\) be an invertible ergodic probability-preserving map on \((I,dx)\).
Consider a skew product \(\mathcal P\) on \(I\times Y\) whose iterates have the form
\[
 \mathcal P^j(x,y)=(\mathcal{T}^jx,yG_j(x)\mathcal R_{v_j(x)}),\qquad j\in\Z .
\]
Here \(G_j\) and \(v_j\) are cocycles over \(\mathcal T\) with values in \(G\) and
\(\T\), respectively. The commuting right actions of \(G\) and \(\T\)
preserve \(m_Y\), so \(\mathcal P\) preserves \(dx\,dm_Y\).

\begin{enumerate}[label=\textup{(\roman*)},leftmargin=*]
\item The cocycle \(G_j\) satisfies the return estimates
\eqref{stat:edges} with exponent \(\kappa\) and some \(0<\rho<1\).
\item On each central Fourier mode the action on \(Y\) satisfies
\eqref{con:matrixcoefficient} with \(C^1\) norms. For finite Fourier
sums it satisfies the mixing bound \eqref{con:bandmixbound} even after
independent central rotations.
The Fourier projections for the central circle contract the \(C^1\) norm and commute with
translations. The \(C^1\) norm of a product is bounded by a constant times
the product of the norms, and for some \(a>0\) we have
\begin{equation}
 \|B(\cdot g)\|_{C^1}\le Ce^{ar(g)}\|B\|_{C^1}.\label{stat:translation-norm}
\end{equation}
\end{enumerate}
For the return map of \(F_t\), Proposition~\ref{con:occupation}
gives \textup{(i)} with \(\rho=\eta/\Lambda\). Equation~\eqref{con:translationnorm}
and Propositions~\ref{con:modegap} and~\ref{con:bandmix} give \textup{(ii)}.

For an observable \(B(x,y)=B_x(y)\), define
\begin{equation}
 Z_i(x,y)=B(\mathcal P^i(x,y)),\qquad S_nB=S_n^{\mathcal P}B=\sum_{i=0}^{n-1}Z_i .
 \label{stat:induced-sums}
\end{equation}
Throughout this section \(\E_Y\) denotes expectation with respect to
\(m_Y\) at fixed \(x\). In a partial sum or maximum, \(i<n\) and \(j\le n\)
mean \(0\le i<n\) and \(0\le j\le n\), respectively. Lags range over
\(\Z\). Suppose that \(B^1,\ldots,B^d\) have mean zero on almost every
fibre, that is, \(m_Y(B_x^a)=0\) for almost every \(x\) and each \(a\).
For \(Z_i^a=B^a\circ\mathcal P^i\), define
\begin{equation}
 C_{ab,j}(x)=\E_Y[Z_0^aZ_j^b],\qquad
 \mathsf C_{ab}=\sum_{j\in\Z}\int_I C_{ab,j}(x)\,dx .
 \label{stat:covariances}
\end{equation}
The series converges absolutely under the hypotheses below. In the
scalar case let \(c_j=C_{11,j}\) and \(V_B=\mathsf C_{11}\).

\begin{theorem}[Invariance principle for the return map]\label{stat:criterion}\label{stat:finiteband}\label{stat:finiteR}
Assume \textup{(i)} and \textup{(ii)}. Let \(B^1,\dots,B^d\) be real
observables, measurable in \(x\), with mean zero on almost every fibre.
Suppose there is a function \(w\ge1\) in \(L^p(I)\) for every finite
\(p\) such that for each \(B=B^a\), either \(B\) has finitely many central
Fourier modes and \(\|B_x\|_{C^1}\le K w(x)\), or, for every integer
\(N\ge1\),
\begin{equation}
 \|(B_\ell)_x\|_{C^1}\le K_N(1+|\ell|)^{-N}w(x).\label{stat:rapid-envelope}
\end{equation}
The polygonal paths of the normalised sums \(n^{-1/2}S_jB^a\),
\(0\le j\le n\), converge jointly to Brownian motion with covariance matrix
\(\mathsf C\) at time one. For each linear combination of finitely many
path evaluations, the conditional characteristic function converges in
\(L^1(dx)\) to the corresponding Brownian characteristic function.
The same conclusions hold under any fixed initial distribution
\(\rho_0(x)dx\,dm_Y\), with conditional convergence in \(L^1(\rho_0\,dx)\).
One may also add a mean-zero base observable \(\phi\) to a coordinate if
\begin{equation}
 n^{-1/2}\max_{0\le j\le n}|S_j^{\mathcal T}\phi|\longrightarrow0
 \quad\text{in probability under }dx .
 \label{stat:negligible-base}
\end{equation}
For convergence of the paths it suffices that \eqref{stat:rapid-envelope} hold for one integer
\(N>\max(D_0+1,4\kappa/3+1/2)\), where \(D_0\) is the exponent in
\eqref{stat:maximal-bound} for a fixed \(q>6\).

For a single observable \(B\), the scalar CLT at \(t=1\) requires only
\eqref{stat:rapid-envelope} for one integer \(N>2\kappa(1-1/q)+1/2\)
for some \(q>2\). Then \(\sum_{j\in\Z}\|c_j\|_1<\infty\), and the
conditional characteristic function of \(n^{-1/2}S_nB\) converges in
\(L^1(\rho_0\,dx)\) to that of \(\mathcal N(0,V_B)\) for every fixed
base density \(\rho_0\). The same limit holds on adding a centred base
observable \(\phi\) with \(n^{-1/2}S_n^{\mathcal T}\phi\to0\) in probability under \(dx\).
\end{theorem}

\subsection{Conditional moments and tightness}

In the cumulant method of Bj\"orklund and Gorodnik \cite{BG}, multiple
mixing on the fibre bounds the joint cumulants conditional on \(x\)
for observables with finitely many Fourier modes.
The weighted return estimate then gives convergence to zero in
\(L^1(dx)\) for the cumulants of order at least three of the normalised
sums. For the covariance we apply the ergodic theorem on the base
at each fixed lag. The joint cumulant with respect to \(m_Y\) is
\[
 \cum_Y(X_1,\ldots,X_k)=\sum_{\pi}(-1)^{|\pi|-1}(|\pi|-1)!
          \prod_{C\in\pi}\E_Y\prod_{i\in C}X_i ,
\]
where the sum runs over the partitions of \(\{1,\ldots,k\}\).
The \(k\)th cumulant of a single random variable \(Z\) is
\(\cum_{k,Y}(Z)=\cum_Y(Z,\ldots,Z)\). For fixed \(k\), the constants
\(C_{k,J}\) below grow at most polynomially in \(1+J\).

\begin{lemma}[Cumulant and maximal inequalities]\label{stat:diameter}\label{stat:summedcumulants}\label{stat:maximal}
For \(k\ge2\), let \(B_1,\ldots,B_k\in C^1(Y)\) have Fourier support
in \([-J,J]\), \(J\ge1\). For \(g_1,\ldots,g_k\in G\), let
\(D=\max_{i,j}d(g_i,g_j)\). There exists \(c_k'>0\) such that, with
\(\delta_{k,J}=c_k'(1+J)^{-2k(k-1)}\le1\),
\begin{equation}
 |\cum_Y(B_1(\cdot g_1),\ldots,B_k(\cdot g_k))|
 \le C_{k,J}e^{-\delta_{k,J}D}\prod_i\|B_i\|_{C^1}. \label{stat:diameter-bound}
\end{equation}
Let \(B\) be real with mean zero on almost every fibre and Fourier support in \([-J,J]\), with
\(\|B_x\|_{C^1}\le K w(x)\). Suppose \(w\) has every finite moment and
takes values in \(\{0\}\cup[1,\infty)\). For \(\epsilon=\delta_{k,J}/(k-1)\),
\begin{equation}
 \sum_{0\le i_1,\ldots,i_k<n}\|\cum_Y(Z_{i_1},\ldots,Z_{i_k})\|_{L^1(dx)}
 \le C_{k,J}K^kn\|V_{w,\epsilon}\|_{k-1}^{k-1}. \label{stat:summed-bound}
\end{equation}
The same bound holds for mixed cumulants of observables satisfying
\(\|B_x^a\|_{C^1}\le Kw(x)\). Bounded scalar coefficients may be
included by multiplying \(K\) by their supremum norm.
For \(q>6\), let \(H_q(w)=\|w\|_q+\|w\|_q^{3/2}\).
There are constants \(C,D_0<\infty\), independent of \(n,J,K,w\),
such that under the invariant probability \(dx\,dm_Y\),
\begin{equation}
 \big\|\max_{j\le n}|S_jB|\big\|_4\le C(1+J)^{D_0}K H_q(w)\sqrt n .
 \label{stat:maximal-bound}
\end{equation}
\end{lemma}

\begin{proof}
By multilinearity we may assume $\|B_i\|_{C^1}\le1$. It suffices to
consider $D>0$, since all moments in the cumulant formula have modulus
at most one. For $0\le j\le k$, join $i$ and $i'$ whenever
$d(g_i,g_{i'})\le d_j$, where $d_j=D/(2kQ^{k-j})$ and $Q\ge2$.
Each simple path in the last graph has length at most $(k-1)d_k<D$,
so even this graph is disconnected. The number of components can
therefore decrease at most $k-2$ times. At two consecutive scales
$d_j,d_{j+1}$ the components coincide. Each has diameter at most
$(k-1)d_j$, and different components are separated by more than $Qd_j$.

In each component choose a representative. In any joint moment,
translate the factors belonging to a given component to its representative
and take their product. Each product has Fourier support in $[-kJ,kJ]$.
The product of their $C^1$ norms is at most $C_ke^{a_kd_j}$ by
\eqref{stat:translation-norm}. Take $c_*\asymp_k(1+J)^{-2(k-1)}$
as a common decay rate in \eqref{con:bandmixbound} for orders
$2,\ldots,k$ and frequencies in $[-kJ,kJ]$. The moment then differs
from the product of the moments over the components by at most
$C_{k,J}e^{a_kd_j-c_*Qd_j}$. For $Q=\max(2,\lceil2a_k/c_*\rceil)$
this error is at most $C_{k,J}\exp[-c_*D/(4kQ^{k-1})]$.
On replacing each joint moment by the corresponding product, the
cumulant vanishes by independence between components. Since all the
moments have modulus at most one, the cumulant formula gives
\eqref{stat:diameter-bound}. In particular, $\delta_{4,J}^{-1}$ grows
as $(1+J)^{24}$.

For fixed \(i_1\), the diameter of \(G_{i_1}(x),\ldots,G_{i_k}(x)\)
is at least \((k-1)^{-1}\sum_{j=2}^k d(G_{i_1}(x),G_{i_j}(x))\).
By left invariance and the cocycle identity each distance equals
\(r(G_{i_j-i_1}(\mathcal T^{i_1}x))\). Applying \eqref{stat:diameter-bound},
summing each difference \(i_j-i_1\) over \(\Z\), and using invariance of
\(dx\), we obtain the bound
$C_{k,J}K^k\int w(x)(\sum_j w(\mathcal{T}^jx)e^{-\epsilon r(G_j(x))})^{k-1}dx$
for each \(i_1\). Since \(w=0\) or \(w\ge1\), this gives
\eqref{stat:summed-bound} on summing over \(i_1\).

Similarly, the two-point estimate gives a rate \(\epsilon_J>0\) with
\(\epsilon_J^{-1}\) bounded polynomially in \(1+J\) such that
\begin{equation}
 v_n:=\E_Y[(S_nB)^2]\le C_JK^2\sum_{i<n}V_{w,\epsilon_J}(\mathcal{T}^ix).
 \label{stat:variance-potential}
\end{equation}
Thus $\E|S_nB|^4=\int(\cum_{4,Y}(S_nB)+3v_n^2)dx
\le C_JK^4(n\|w\|_q^6+n^2\|w\|_q^4)$ by \eqref{stat:summed-bound}
and Lemma~\ref{stat:potential} with $p=3,2$. Suppose $n=2^d$.
In the partition of $\{0,\ldots,n-1\}$ into $2^r$ consecutive blocks
of length $n2^{-r}$, stationarity gives the same fourth-moment estimate
for each block sum. Adding these fourth moments bounds the $L^4$ norm
of the maximum of the block sums in absolute value by
$C(1+J)^{D_0}K H_q(w)\sqrt n\,2^{-r/4}$. Each partial sum is a sum of
at most one such block sum from each scale. Summing over $r$ gives
\eqref{stat:maximal-bound}, also for arbitrary $n$ by rounding up to the
next power of two.
\end{proof}

\begin{lemma}[Conditional covariance]\label{stat:covariance}
Suppose the covariances in \eqref{stat:covariances} satisfy
\(\sum_{j\in\Z}\|C_{ab,j}\|_1<\infty\) for every \(a,b\).
Let \(Z_i=(Z_i^1,\ldots,Z_i^d)^\top\). For a bounded step function
\(h:[0,1]\to\R^d\) with finitely many jumps, set
\(U_n=n^{-1/2}\sum_{i=0}^{n-1}h(i/n)^\top Z_i\).
Then
\begin{align}
 \E_Y[U_n^2]&\longrightarrow\int_0^1 h(t)^\top\mathsf C h(t)\,dt
 \quad\text{in } L^1(dx),\label{stat:jointvariance}\\
 n^{-1}\E_Y[(S_n B)^2]&\longrightarrow V_B=\int_I c_0\,dx+2\sum_{j>0}\int_I c_j\,dx
 \quad\text{in } L^1(dx)\quad\text{in the scalar case}.\label{stat:conditional-variance}
\end{align}
In particular $\mathsf C$ is positive semidefinite and the normalised stationary second moments converge.
\end{lemma}

\begin{proof}
Expanding the variance at lag $j$ gives summands
$n^{-1}h_a(i/n)h_b((i+j)/n)C_{ab,j}(\mathcal{T}^ix)$, $0\le i,i+j<n$.
For fixed $j$, replacing $h_b((i+j)/n)$ by $h_b(i/n)$ and extending
the sum over $i$ to the full range $0\le i<n$ changes the result by
$O_h((1+|j|)\|C_{ab,j}\|_1/n)$ in $L^1(dx)$. Indeed only indices
within $|j|$ of a jump or an endpoint contribute to the difference.
On each interval of constancy of $h$, the ergodic averages converge in
$L^1$, by the mean ergodic theorem and truncation. Absolute summability
of $\|C_{ab,j}\|_1$ permits passage to the limit in the sum over $j$.
Stationarity gives $\int C_{ab,-j}=\int C_{ba,j}$, so $\mathsf C$ is
symmetric. Constant $h$ give $h^\top\mathsf C h\ge0$.
\end{proof}

\begin{proof}[Proof of Theorem~\ref{stat:criterion}]
Suppose first that all observables have Fourier support in $[-J,J]$
for a fixed $J$. A common bound $w$ is given by the sum of
the bounds for the individual coordinates. Two-point mixing and
Lemma~\ref{stat:potential} imply $\sum_j\|C_{ab,j}\|_1<\infty$ for
every $a,b$. For the weighted sums $U_n$ of Lemma~\ref{stat:covariance},
the conditional variances converge by \eqref{stat:jointvariance},
and $\|\cum_{k,Y}(U_n)\|_1=O(n^{1-k/2})$ for $k\ge3$ by
\eqref{stat:summed-bound}. Every subsequence has a further subsequence
on which all these cumulants converge for almost every $x$. The
conditional moments along this subsequence converge to the moments
of the centred Gaussian with the limiting variance, including when
that variance is zero. Since the Gaussian distribution is determined
by its moments, the conditional characteristic functions converge
along the subsequence. Their modulus is bounded by one, so the
subsequence criterion gives convergence in $L^1(dx)$ for the full sequence.

Step functions $h$ give all linear combinations of path evaluations
up to finitely many interpolation terms, each of $L^2$ norm
$O(n^{-1/2})$. For each coordinate path $\mathcal W_n$, the maximal
bound \eqref{stat:maximal-bound} gives
\begin{equation}
 \E|\mathcal W_n(t)-\mathcal W_n(s)|^4\le C_B|t-s|^2.
 \label{stat:kolmogorov}
\end{equation}
Indeed, for $0\le t-s<1/n$ the interpolation coefficients sum to
$n(t-s)$. For $t-s\ge1/n$ there are at most $n(t-s)$ full increments
and at most two fractional increments. The fourth-moment bound gives
tightness and hence joint convergence in law.

In the full Fourier series, two modes have zero covariance unless
their frequencies sum to zero. For frequencies
\(\ell,-\ell\), \eqref{con:matrixcoefficient} and
\eqref{stat:potential-bound} with \(p=1\), \(q>2\) give the following
bound for the sum over lags of the \(L^1(dx)\) norms of the covariances
\begin{equation}
 C_qK_N^2\|w\|_q^2(1+|\ell|)^{-2N+2\beta_q},\qquad
 \beta_q=2\kappa(1-1/q),\qquad \beta_3=4\kappa/3 .
 \label{stat:fourier-covariance}
\end{equation}
The bound \eqref{stat:fourier-covariance} also holds for mixed coordinates.
For \(N>1/2\), orthogonality and square summability of the mode norms
give convergence of the Fourier truncations in \(L^2(dx\,dm_Y)\).
Uniqueness of Fourier coefficients on the central circle identifies the
limit with \(B\). Let \(B^{>J}=\sum_{|\ell|>J}B_\ell\).
For $N>\beta_q+1/2$ the covariance series thus converges absolutely,
and the covariance matrices of the truncated observables converge to
$\mathsf C$. By stationarity the sum of \eqref{stat:fourier-covariance}
over $|\ell|>J$ bounds $\sup_n n^{-1}\|S_nB^{>J}\|_2^2$.
For the maximal estimate we pair the Fourier modes to obtain real
observables $B^{(0)}=B_0$ and $B^{(\ell)}=B_\ell+B_{-\ell}$ for
$\ell>0$. For fixed $q>6$, Minkowski's inequality and
\eqref{stat:maximal-bound} applied to each $B^{(\ell)}$ give
\begin{align}
 \sup_n n^{-1/2}\|\max_{j\le n}|S_jB^{>J}|\|_4
 &\le C_N H_q(w)\sum_{\ell>J}(1+\ell)^{D_0-N},\label{stat:fourier-maximal-tail}\\
 \sup_n n^{-1/2}\|\max_{j\le n}|S_j(B\,1_{I\setminus A_K})|\|_4
 &\le C_B H_q(w1_{I\setminus A_K})\longrightarrow0,\quad A_K\uparrow I .
 \label{stat:roof-maximal-tail}
\end{align}
The first inequality follows for finite Fourier sums and then by
Fatou's lemma, since the Fourier series converges absolutely on almost
every fibre. The second follows by summing over all frequencies with
\(w\) replaced by \(w1_{I\setminus A_K}\).

Testing against bounded Lipschitz functions, we obtain convergence in
law for the full series at time one from the uniform $L^2$ tail bound.
The maximal bound \eqref{stat:fourier-maximal-tail} gives convergence in
path space by the same argument. The Brownian limits of the
truncations converge in law because their covariance matrices converge. Indeed, all these limits can be realised as the positive semidefinite square roots of
these matrices applied to the same standard Brownian motion. For the
conditional characteristic functions we use
$\|\E_Y(e^{iuU}-e^{iuU'})\|_1\le|u|\E|U-U'|$. At the endpoint
\eqref{stat:fourier-covariance} suffices with \(N>\beta_q+1/2\) for
some \(q>2\). For convergence in path space we use \(q=3\) in the
covariance bound and \(N>D_0+1\) in the maximal bound.

For a fixed initial base density $\rho_0$,
$\PP_{\rho_0}(E)\le H\PP(E)+\int_{\{\rho_0>H\}}\rho_0\,dx$.
Letting $H$ tend to infinity gives tightness and
\eqref{stat:negligible-base} under this initial distribution.
The same truncation gives $L^1(\rho_0\,dx)$ convergence of the bounded
conditional characteristic functions. At the endpoint
a base term multiplies the conditional characteristic function by
\(\exp(iuS_n^{\mathcal T}\phi/\sqrt n)\). This factor converges to one in
\(L^1(\rho_0\,dx)\) by boundedness and the assumed convergence in probability.
For paths, \eqref{stat:negligible-base} gives the same conclusion at each
finite collection of times and preserves tightness.
\end{proof}

\section{Suspension flows with logarithmic roof singularities}\label{stat:suspension}

Consider a smooth compact realisation of the suspension, with base
flow \(K_t\), extension \(F_t\) and continuous-time cocycles \(g_t\)
in \(G\) and \(\upsilon_t\) in \(\T\). For the base return map
\(\mathcal T\) with roof function \(f\), the return times are
\(f_j=S_j^{\mathcal T}f\), \(j\in\Z\). In particular,
\(G_j(x)=g_{f_j(x)}(x)\) and \(v_j(x)=\upsilon_{f_j(x)}(x)\) for the
return map \(\mathcal P\). The invariant suspension measure is
\(d\mu=dx\,dm_Y\,du/\bar f\) on \(0\le u<f(x)\), where
\(\bar f=\int_I f\,dx\). Its marginal on \(I\) has density \(f/\bar f\).

For a flow observable \(A\), let \(a(z)=\int_Y A(z,y)\,dm_Y(y)\) be its
fibre average on the surface. Integration up to the first return gives the induced observable
\begin{equation}
 \begin{aligned}
 J_A(x,y)&=B_x(y)+b_a(x),\\
 B_x(y)&=\int_0^{f(x)}(A-a)(K_sx,yg_s(x)\mathcal R_{\upsilon_s(x)})\,ds,\\
 b_a(x)&=\int_0^{f(x)}a(K_sx)\,ds .
 \end{aligned}
 \label{stat:passage}
\end{equation}
We apply Theorem~\ref{stat:criterion} to the fibre-centred term \(B_x\)
using the Fourier coefficient bound \eqref{stat:passage-envelope}.
For centred \(A\), Lemma~\ref{stat:baseprofile} makes the partial sums
of \(b_a\) negligible after division by \(\sqrt n\). The same estimate
for \(f-\bar f\) controls the differences between the return times
\(f_j\) and \(j\bar f\).

\begin{lemma}[Maximal estimate for logarithmic singularities]\label{stat:baseprofile}
Suppose the discrepancy bound \eqref{con:bvbound} holds for
\(\alpha_h<\gamma<1/2\). Let \(D\) be a finite set containing the branch
endpoints, and let \(d(x,D)=\min_{z\in D}|x-z|\). If \(\phi\) has mean
zero, belongs to \(C^1\) on each component of \(I\setminus D\) and satisfies
\begin{equation}
 |\phi(x)|\le C(1+|\log d(x,D)|),\qquad |\phi'(x)|\le C/d(x,D),\label{stat:logprofile}
\end{equation}
then for every finite $p\ge1$
\begin{equation}
 \|\max_{j\le n}|S_j^{\mathcal T}\phi|\|_p\le C_{p,\gamma,\phi}n^\gamma\log(2+n).
 \label{stat:base-maximal}
\end{equation}
In particular \eqref{stat:negligible-base} holds for every fixed initial
distribution on the base that is absolutely continuous with respect to \(dx\).
\end{lemma}

\begin{proof}
Let $\phi_\epsilon=\phi\,1_{\{d(x,D)\ge\epsilon\}}$.
Integration of the derivative bound in \eqref{stat:logprofile},
including the jumps at the cutoff points, gives total variation
$O(1+|\log\epsilon|)$. Since $\phi$ has mean zero, the mean of
$\phi_\epsilon$ is $O(\epsilon(1+|\log\epsilon|))$. With probability at
least $1-C_Dn\epsilon$ the first $n$ iterates avoid the deleted intervals.
On this event all partial sums agree with those of $\phi_\epsilon$.
For $\epsilon=e^{-v}/(2C_Dn)$, $v\ge0$, the discrepancy bound applied to
the centred cutoff therefore gives a bound $Cn^\gamma(\log(2+n)+v)$
for the maximum, outside a set of measure at most $e^{-v}$.
Integration of this tail estimate proves \eqref{stat:base-maximal}.
Since $\gamma<1/2$, division by $\sqrt n$ gives convergence in probability
to zero, also under every fixed absolutely continuous initial distribution.
\end{proof}

In the scalar suspension CLT of Melbourne and T\"or\"ok
\cite[Theorem~1.1]{MT}, division by the mean roof converts the variance
per return to the variance per unit time. Here the maximal discrepancy
bound for the roof controls this change of time along the whole path.

\begin{theorem}[Suspension limit]\label{stat:flowwip}\label{stat:profile-envelope}
Suppose the return map satisfies \textup{(i)} and \textup{(ii)} of
Subsection~\ref{stat:contract}. Assume that \(f\) is bounded away from
zero and has moments of all orders. Suppose \(f-\bar f\) and the
centred induced observables \(b_a-\int_I b_a\,dx\) of smooth base
functions \(a\) satisfy the hypotheses of Lemma~\ref{stat:baseprofile}.
For \(0\le s\le f(x)\), assume that translation on the fibre by
\(g_s(x)\mathcal R_{\upsilon_s(x)}\) commutes with differentiation in
the central circle direction and has operator norm at most \(C(1+f(x))^d\)
on \(C^1(Y)\) for some fixed \(d\). Then every centred smooth observable
\(A\) satisfies the WIP, jointly for finite collections, with
\begin{equation}
 \sigma_F^2(A)=V_B/\bar f. \label{stat:flowvariance}
\end{equation}
The flow is ergodic, and the same assertions hold for its smooth factors. In
particular they hold for the auxiliary flow $F_t$ and its five-dimensional
factor $\Psi_t$ under their invariant probabilities $\mu,m_S$.
\end{theorem}

\begin{proof}
Invariance of $m_Y$ gives $m_Y(B_x)=0$, and integration in suspension
coordinates gives $\int_I b_a\,dx=\bar f\,\mu(A)$. For the
$\ell$th Fourier coefficient of $B_x$, integrate by parts $N$ times
in the circle variable and use the translation bound for one further
derivative in the fibre. This gives, after integration up to time $f(x)$,
\begin{equation}
 \|(B_\ell)_x\|_{C^1}\le C_N\|A\|_{C^{N+1}}(1+|\ell|)^{-N}(1+f(x))^{d+1}.
 \label{stat:passage-envelope}
\end{equation}
The function $(1+f)^{d+1}$ has moments of all orders and is independent
of $N$. Thus Theorem~\ref{stat:criterion} and Lemma~\ref{stat:baseprofile}
give the joint WIP for $J_A$ with variance $V_B$, also for the initial
base density $f/\bar f$.

For an initial point on the section the integral \(I_v A=I_v^F A\)
satisfies \(I_{f_j}A=S_jJ_A\) at each return. Consequently, for
$j_T(t)=\lfloor Tt/\bar f\rfloor$,
\begin{equation}
 \sup_{0\le t\le1}|I_{Tt}A-S_{j_T(t)}J_A|
 \le\|A\|_\infty\big(\bar f+\max_{j\le T/\bar f+1}|f_j-j\bar f|\big).
 \label{stat:deterministic-clock-comparison}
\end{equation}
For $n=\lfloor T/\bar f\rfloor$, the linearly interpolated sum at $t$
lies between the two return integrals with $j=\lfloor nt\rfloor$ and
$j=\lceil nt\rceil$. Both differ from $I_{Tt}A$ by at most the
right-hand side of \eqref{stat:deterministic-clock-comparison} with
$2\bar f$ in place of $\bar f$, since $|Tt-j\bar f|\le2\bar f$.
By Lemma~\ref{stat:baseprofile} the resulting error is
$o_{\PP}(\sqrt T)$. The variance factor in \eqref{stat:flowvariance}
follows from $\sqrt{n/T}\to\bar f^{-1/2}$. An initial point with
suspension coordinate $0\le u<f(x)$ changes the normalised path by at
most $2u\|A\|_\infty/\sqrt T$ in supremum norm, which tends to zero
in probability under $\mu$. At $t=1$ the same comparison proves the
scalar CLT whenever that limit alone is known for the return map.

A smooth observable on a factor pulls back to a smooth observable on
the suspension. For ergodicity, the scalar CLT implies that the time
average of every centred smooth observable tends to zero in probability.
By the mean ergodic theorem its projection onto the invariant subspace
of $L^2(\mu)$ is therefore zero. Density of smooth observables gives
ergodicity.

For the flow constructed above, Lemma~\ref{con:roof} gives
\eqref{stat:logprofile} for \(b_a\) whenever \(A\in C^1\), and for
the roof \(f\). Lemma~\ref{con:passagenorm} gives \(d=2\), so the
weight in \eqref{stat:passage-envelope} is \((1+f)^3\).
\end{proof}

To transfer the limit to the invariant probability of a time change,
we use Zweim\"uller's argument for asymptotically invariant random
variables of ergodic maps under absolutely continuous initial
distributions \cite[Theorem~1]{Zweimueller}. For ergodic integrals the required
invariance follows by translating the interval of integration.

\begin{lemma}[Change of initial distribution]\label{stat:initiallaw}
Let $\Phi$ be an ergodic flow with invariant probability $\mu$, let $B$
be a bounded $\mathbb R^d$-valued observable, and let $d_T\to\infty$.
If $I^\Phi_{Tt}B/d_T$
converges in law under $\mu$, on a compact time interval or at its
endpoint, it has the same limit under every fixed initial law
absolutely continuous with respect to $\mu$.
\end{lemma}
\begin{proof}
Translating the initial point by $\Phi_h$ changes the normalised path
by at most $2|h|\|B\|_\infty/d_T$ in supremum norm. For an initial
density $p$, let $p_H=H^{-1}\int_0^H p\circ\Phi_{-h}\,dh$. Against
any bounded $1$-Lipschitz test function, expectations under $p$ and
$p_H$ differ by at most $H\|B\|_\infty/d_T$. For fixed $H$ this
bound tends to zero as $T\to\infty$. The mean ergodic theorem and
truncation give $p_H\to1$ in $L^1$ as $H\to\infty$.
\end{proof}

\begin{theorem}[Scalar CLT for $C^5$ observables]\label{stat:scalarC5}
For each of the flows $F_t$ and $\Psi_t$ in \eqref{con:flow}, every centred
$C^5$ observable satisfies the scalar CLT under every fixed absolutely
continuous initial law. The variance is $V_B/\bar f$, and the induced
covariance series defining $V_B$ converges absolutely.
\end{theorem}

\begin{proof}
For $A\in C^5$, the Fourier coefficient estimate
\eqref{stat:passage-envelope} holds with $N=4$ and weight $w=(1+f)^3$.
Since $\kappa_*<7/2$ by \eqref{con:exponents}, we may choose $q>2$
close enough to two that $\beta_q=2\kappa_*(1-1/q)<7/2$.
Summing \eqref{stat:fourier-covariance} over $|\ell|>J$ gives
\begin{equation}
 \sup_n n^{-1}\|S_nB^{>J}\|_2^2\le C_q\|A\|_{C^5}^2\|w\|_q^2
 \sum_{|\ell|>J}(1+|\ell|)^{-8+2\beta_q}\longrightarrow0 \quad(J\to\infty) .
 \label{stat:C5-tail}
\end{equation}
Since \(4>\beta_q+1/2\), the scalar conclusion of Theorem~\ref{stat:criterion}
gives the CLT for the sums of \(B\) under every fixed initial base
density. The term \(b_a\) in \eqref{stat:passage} has mean zero
because \(\mu(A)=0\), and its contribution divided by \(\sqrt n\) tends
to zero by Lemma~\ref{stat:baseprofile}, so the CLT passes to \(J_A\).
The comparison at \(t=1\) in the proof of Theorem~\ref{stat:flowwip}
gives the CLT for the flow. Lemma~\ref{stat:initiallaw} gives the
same limit under every absolutely continuous initial distribution.
\end{proof}

The induced observable \(J_b\) for the lifted eigenfunction \(b\) has
positive covariance at every lag. Summing these covariances gives a
positive limiting variance and the correlation integral used in
Appendix~\ref{var:section}.

\begin{proposition}[Variance of the lifted eigenfunction]\label{stat:positivevariance}
For the flow \(F_t\) of \eqref{con:flow}, let \(b\) be the lift of a real
eigenfunction of eigenvalue \(s(1-s)\), \(1/2<s<1\), on the hyperbolic
surface \(L\). Let \(c_j\) be the covariance \eqref{stat:covariances}
for its induced observable \(J_b\). With $C_b(t)=\int b\,b\circ F_t\,d\mu$,
\begin{align}
 0<\sigma_F^2(b)&=\bar f^{-1}\sum_{j\in\Z}\int_I c_j\,dx
 =\int_\R C_b(t)\,dt=2\int_0^\infty C_b(t)\,dt<\infty,\label{stat:positive-identity}\\
 T^{-1}\|I_T b\|_2^2&\longrightarrow\sigma_F^2(b).\label{stat:spherical-moment-limit}
\end{align}
The same identities hold on the five-dimensional factor where $b$ descends.
\end{proposition}

\begin{proof}
The centred analytic lift $b$ is invariant under $K$ and the central
circle. Its normalised bi-$K$-invariant matrix coefficient solves the
radial eigenfunction equation with value one at the identity. The
integral formula for the spherical function \cite[Introduction, \S4.2]{Helgason} gives
\begin{equation}
 \int_Y b(y)b(yg)\,dm_Y=\|b\|_2^2\varphi_s(g),\qquad
 \varphi_s(g)=\frac1{2\pi}\int_0^{2\pi}(\cosh r(g)-\sinh r(g)\cos\theta)^{-s}d\theta>0 .
 \label{stat:spherical-coefficient}
\end{equation}
Applying this identity to the two integrals defining the covariance of \(J_b\) gives
\begin{equation}
 c_j(x)=\|b\|_2^2\int_0^{f(x)}\int_0^{f(\mathcal{T}^jx)}
 \varphi_s\big(g_u(x)^{-1}G_j(x)g_v(\mathcal{T}^jx)\big)\,dv\,du .
 \label{stat:positive-passage}
\end{equation}
Every summand of the absolutely convergent covariance series is positive,
and in particular \(\int_I c_0\,dx>0\). In suspension coordinates, fix the
initial suspension coordinate \(u\in[0,f(x))\). The intervals \(t=f_j(x)+v-u\),
\(0\le v<f(\mathcal T^jx)\), \(j\in\Z\), partition the time axis.
After integration over the fibre, \eqref{stat:spherical-coefficient}
makes the integrand positive. Tonelli's theorem and
\eqref{stat:positive-passage} therefore give
\(\int_\R C_b(t)\,dt=\bar f^{-1}\sum_{j\in\Z}\int_I c_j\,dx\).
By stationarity \(C_b\) is even and
\(T^{-1}\|I_Tb\|_2^2=2\int_0^T(1-t/T)C_b(t)\,dt\).
Dominated convergence proves \eqref{stat:spherical-moment-limit}.
\end{proof}

\section{Time changes and return maps}\label{stat:transfers}

The suspension over \(I\times Y\) with roof \(f\) gives the limit laws
for \(F\) and its five-dimensional factor \(\Psi\).
Theorem~\ref{stat:timechange} transfers the limits for \(\Psi\) to the
flow of \(W=V/k_\circ\). Every smooth observable on the global section
\(p=0\) of \(F\) is the integral of a smooth flow observable up to the
next return. A time change that makes the return time identically one
then expresses the Birkhoff sums for \(Q\) as ergodic integrals over
integer times.

\begin{theorem}[Time changes]\label{stat:timechange}
Let $V$ be a smooth vector field on a compact manifold whose flow preserves
an ergodic probability $\mu$. Given a positive smooth function $k$, let
$a=\mu(k)$ and $\mu_k=k\mu/a$. The WIP holds for all smooth observables
of mean zero for $(V,\mu)$ if and only if it holds for all smooth
observables of mean zero for $(V/k,\mu_k)$. The equivalence
also holds for the joint WIP. For the scalar CLT the same assertion holds
in any differentiability class containing the positive smooth functions
and closed under multiplication by them. If $\mu_k(A)=0$, then
\begin{equation}\label{stat:clockvariance}
 \sigma_{V/k}^2(A)=\sigma_V^2(kA)/a .
\end{equation}
\end{theorem}
\begin{proof}
Let $I_u=I_u^{\Phi^V}$, where $\Phi^V$ is the flow of $V$. Both flows
have the same invariant sets, and $\int(V/k)f\,d\mu_k=a^{-1}\int Vf\,d\mu=0$.
For $B=kA$, the change of variables along an orbit gives
\begin{equation}\label{stat:clockidentity}
 I_t^{V/k} A=I_{\tau_t} B,\qquad I_{\tau_t}k=t,\qquad \mu(B)=0.
\end{equation}
Birkhoff's ergodic theorem gives $I_u k-au=o(u)$ almost surely, and
the error is uniformly $o(T)$ on $0\le u\le CT$ for every fixed $C>0$.
Since $\min k>0$, it follows that $\tau_{Tt}/T\to t/a$ almost surely,
uniformly on compact time intervals. Suppose that $d_T\to\infty$ and
$I_{T\cdot}B/d_T\Rightarrow Z$ on compact intervals, where $Z$ has
continuous paths. By Lemma~\ref{stat:initiallaw} the same convergence
holds under $\mu_k$. Composition with $t\mapsto\tau_{Tt}/T$ gives the
limit $Z(\cdot/a)$, also for vector-valued paths. For a Brownian limit,
the scaling identity gives \eqref{stat:clockvariance}.

For the scalar CLT, set $u=T/a$ and combine the CLT for $k-a$ with
Lemma~\ref{stat:initiallaw} to obtain
$|\tau_T-u|\le |I_u(k-a)|/\min k=O_{\PP}(\sqrt T)$ under $\mu_k$.
For each fixed $H$, the two-sided ergodic theorem for $B$ gives
\begin{equation}\label{stat:short-window}
 \sup_{|v|\le H\sqrt T}|I_vB|=o(\sqrt T)\quad\text{almost surely}.
\end{equation}
Evaluating the supremum in \eqref{stat:short-window} at $\Phi^V_u z$
preserves its law under $\mu$. Since $d\mu_k/d\mu$ is bounded, the
shifted supremum is also $o_{\PP}(\sqrt T)$ under $\mu_k$.
Letting $H\to\infty$, we obtain $I_{\tau_T}B-I_u B=o_{\PP}(\sqrt T)$.
The scalar CLT at time $u$ now gives \eqref{stat:clockvariance}. The
converse follows by applying the same argument to $V/k$ and $1/k$.
\end{proof}

\begin{corollary}[Smooth global sections]\label{stat:sectionwip}\label{stat:scalarsection}
Let $F$ be an ergodic smooth flow on a closed manifold with a positive
smooth invariant probability $\mu$. Suppose that $F$ has a closed smooth
global section with first return map $Q$, smooth return time $r>0$ and
transverse probability $\nu$. If all centred smooth observables for $F$
satisfy the WIP, the same holds for $Q$, with joint convergence if it
holds for $F$. The implication also holds for the scalar CLT for all
centred $C^j$ observables, $1\le j\le\infty$.

Every observable on the section of the indicated class and of mean zero
under $\nu$ is the induced observable $J_A(z)=\int_0^{r(z)}A(F_s z)\,ds$
of a centred flow observable $A$ of the same class. For every such $A$,
\begin{equation}\label{stat:sectionvariance}
 \sigma_Q^2(J_A)=\nu(r)\,\sigma_F^2(A).
\end{equation}
\end{corollary}
\begin{proof}
Choose $\psi\ge0$ smooth with integral one and compact support in
$(0,\min r)$. For $0<\epsilon<1/\max r$ and $0\le s<r(z)$, define
\[
 \kappa(F_s z)=\epsilon+(1-\epsilon r(z))\psi(s).
\]
This function is positive, is smooth across the section and integrates
to one between successive returns. Since $d\mu=d\nu\,ds/\nu(r)$,
we have $\mu(\kappa)=1/\nu(r)$. The flow after the time change is a
suspension with constant roof one and invariant probability $d\nu\,du$,
$0\le u<1$. For an initial point on the section, the integral of $A/\kappa$
over $n$ time units equals the $n$-term sum of $J_A$. Allowing an initial phase
$u$ or interpolating linearly between successive integers changes this
comparison by $O(\|A/\kappa\|_\infty)$ uniformly in time.
Theorem~\ref{stat:timechange} gives \eqref{stat:sectionvariance}.
For an observable $a$ on the section, $A(F_s z)=\psi(s)a(z)$ satisfies
$J_A=a$ and $\mu(A)=\nu(a)/\nu(r)$.
\end{proof}

\begin{proof}[Proof of Theorem~\ref{main:existence}]
Let $k_\circ$ be the analytic speed \eqref{con:clock} of the circle coordinate
$p$ in the auxiliary flow $F_t$. Theorems~\ref{stat:flowwip}
and~\ref{stat:scalarC5} give the joint WIP for smooth observables and
the scalar CLT for $C^5$ observables of $F_t$ and of its five-dimensional
factor, the flow of $V$ under $m_S$.
Theorem~\ref{stat:timechange} gives both limits for $W=V/k_\circ$ under
$\nu=\nu_{k_\circ}$. The analytic observable $B=b/k_\circ$ has variance
$\sigma_W^2(B)=\sigma_V^2(b)/m_S(k_\circ)>0$ by Proposition~\ref{stat:positivevariance}.
By Proposition~\ref{con:globalsection}, $Q=\Phi^W_1$ is the first
return map of $F_t$ on $p=0$, with transverse probability $\nu$.
Corollary~\ref{stat:sectionwip} therefore gives both limit laws for $Q$.

Fix $m\ge1$ and a $\nu$-centred observable $u$ for $R_m=\Phi^W_{1/m}$.
Since $R_m^m=Q$, grouping terms in blocks of length $m$ gives
$S_{mj}^{R_m}u=S_j^Q U_m$, where $U_m=S_m^{R_m}u$. The incomplete block and linear
interpolation contribute $O(m\|u\|_\infty/\sqrt n)$ uniformly to the
normalised path. There are $\lfloor n/m\rfloor$ complete blocks, so both limits
pass to $R_m$, with $\sigma_{R_m}^2(u)=\sigma_Q^2(U_m)/m$. The analytic
observable $u=I^{W}_{1/m}B$ satisfies $S_n^{R_m}u=I^W_{n/m}B$ and
hence has limiting variance $\sigma_W^2(B)/m>0$. Proposition~\ref{con:entropy}
and $h_{\rm top}(R_m^m)=m h_{\rm top}(R_m)$ give $h_{\rm top}(R_m)=0$.
Smooth dependence on time gives $R_m\to\operatorname{id}$ in $C^\infty$.
\end{proof}

\subsection{Abel--Jacobi coordinates for the flow}
On each genus-two surface $C=\Sigma,L$, choose a point $p_C$, an
integral basis $\gamma_1^C,\ldots,\gamma_4^C$ of $H_1(C;\mathbb Z)$,
and the real harmonic one-forms $\eta_1^C,\ldots,\eta_4^C$ with
$\int_{\gamma_i^C}\eta_j^C=\delta_{ij}$. Let
$\alpha_i=\eta_i^\Sigma$ and $\beta_j=\eta_j^L$. Since the periods are
integral, the following coordinates are independent of the path from $p_C$ to $p$.
\[
 Z_C(p)_j=\exp\!\left(2\pi\mathrm i\int_{p_C}^p\eta_j^C\right),
 \qquad 1\le j\le4 .
\]

\begin{corollary}[Euclidean realisation]\label{stat:euclidean}
The map
\[
 \jmath(x,p,v)=\bigl(Z_\Sigma(x),Z_L(p),(\beta_j(v))_{j=1}^4\bigr),
 \qquad (x,p,v)\in\Sigma\times T^1L ,
\]
is a real-analytic embedding into
$\mathbb C^4\times\mathbb C^4\times\mathbb R^4=\mathbb R^{20}$.
Let $z_i,w_j,r_j$ denote the respective coordinates. At $(p,v)$ let
$e$ be the clockwise rotation of $v$ by $\pi/2$, and define
\[
 h=\xi(X)(x),\qquad \zeta=e+hv,\qquad
 k=k_\circ(x,p,v)=\Omega_0-\theta\omega_\chi(\zeta).
\]
On the image of $\jmath$ the flow of $W$ satisfies
\begin{equation}\label{stat:euclidean-field}
 \dot z_i=\frac{2\pi\mathrm i z_i\,\alpha_i(X)}{k},\qquad
 \dot w_j=\frac{2\pi\mathrm i w_j\,\beta_j(\zeta)}{k},\qquad
 \dot r_j=\frac{(\nabla_\zeta\beta_j)(v)-\beta_j(e)}{k},
\end{equation}
where $\nabla$ is the Levi--Civita connection of the hyperbolic metric
on $L$. The time-one map on the image is $\jmath Q\jmath^{-1}$. The
flow and its time-$1/m$ maps satisfy the conclusions of
Theorem~\ref{main:existence} with invariant probability $\jmath_*\nu$.
\end{corollary}

\begin{proof}
The real and imaginary parts of a basis of holomorphic differentials
span the real harmonic one-forms. The basis $\eta_j^C$ identifies the
period lattice with $\mathbb Z^4$, so $Z_C$ is the Abel--Jacobi
embedding in real period coordinates \cite[Theorem~5.12]{Gunning}. The first two blocks of
$\jmath$ determine $x$ and $p$. Since $dZ_L$ is injective, the
four values $\beta_j(v)$ then determine $v$. A tangent vector in the
kernel of $d\jmath$ likewise has zero base components. Its vertical
component $\delta v$ satisfies $\beta_j(\delta v)=0$ for every $j$,
so it too vanishes. Compactness now gives the analytic embedding.

At $i$ in the upper half-plane choose $v$ pointing upward and $e$
pointing right, and transport this frame by $g$ to identify
$\Gamma g$ with $(p,v)$. Right translation by $a_t$ gives the
geodesic with velocity $v$ and parallel-transports $v$. Right
translation by $u_t$ moves the point with velocity $e$. In the metric
$y^{-2}(du^2+dy^2)$ one has
$\nabla_{y\partial_u}(y\partial_y)=-y\partial_u$, so the covariant
derivative of $v$ along this horocycle is $-e$. Hence along an orbit
of $V$ the velocity of $p$ is $\zeta=e+hv$ and the covariant
derivative of $v$ is $-e$. Equation~\eqref{con:clock} gives
$k=\Omega_0-\theta\omega_\chi(\zeta)$. Differentiating $\jmath$ along
$V$ and dividing by $k$ yields \eqref{stat:euclidean-field}. The
assertions about the invariant probability and the limit laws follow
by conjugacy.
\end{proof}

\subsection{An infinite family of exchanges}
The ratio of the second to the first Lyapunov exponent can be arbitrarily
small for periodic-type four-interval exchanges, as Conze and Fr\k{a}czek
showed by construction \cite[Appendix~B]{CF}. We construct five-interval exchanges with the
same property for which the sums of the heights over distinct prefixes
of a return word are distinct. Consequently the same homogeneous fibre
can be used for all these exchanges.
For $m\ge0$, precede the path \(000101100101\) of Section~\ref{con:construction}
by \(4m\) Rauzy moves with the top interval winning. Four such moves
restore the permutation and have matrix \(I_5+N_0\). The only nonzero entries of \(N_0\) are
\((N_0)_{5j}=1\), \(1\le j\le4\). Since \(N_0^2=0\), the period matrix is
\begin{equation}
 P_m=(I_5+mN_0)P,\qquad (P_m)_{5,\cdot}=(4m+4,6m+6,3m+3,3m+2,2m+2).
 \label{fam:matrix}
\end{equation}
The first four rows agree with \(P\), and \(P_m\ge P\) implies primitivity.
As for \(P\), the Perron root \(\Lambda_m\) and its normalised positive
right eigenvector \(\ell^{(m)}\) give a self-similar exchange on \(I\).

\begin{corollary}[An infinite family]\label{fam:section}\label{fam:theorem}
For each integer $m\ge0$ the self-similar path $0^{4m}000101100101$ gives a
real-analytic flow on a closed five-manifold. The flow, its time-one
map and each time-$1/j$ map ($j\ge1$) have zero topological entropy
and satisfy the joint WIP for smooth observables. Each admits an analytic
observable of positive limiting variance. For each fixed $m$, the time-$1/j$ maps converge
to the identity in $C^\infty$ as $j\to\infty$.
For this base the exponent in \eqref{con:sharpheight} is
$\log\eta_m/\log\Lambda_m$, where $\eta_m$ is the
smaller of the two eigenvalues of $P_m$ exceeding one. These exponents
tend to zero as $m\to\infty$. In particular, a subsequence of these
examples has pairwise distinct height exponents.
\end{corollary}
\begin{proof}
From \eqref{fam:matrix} we obtain
\begin{equation}
 \det(xI_5-P_m)=(x-1)[x^4-(2m+8)x^3+(5m+15)x^2-(2m+8)x+1].
 \label{fam:characteristic}
\end{equation}
The quartic gives \(y=x+x^{-1}=y_\pm=m+4\pm\sqrt{D_m}\), where
\(D_m=m^2+3m+3\). Since \(m+3/2<\sqrt{D_m}<m+2\), we have
\(2<y_-<5/2\) and \(y_+\ge4+\sqrt3\). The two roots exceeding one
therefore satisfy \(1<\eta_m<2\) and \(\Lambda_m>5\), respectively.
Moreover, \(y_+\sim2m\) and \(y_-\to5/2\), so \(\Lambda_m\sim2m\)
and \(\eta_m\to2\).

The field \(K=\mathbb Q(\sqrt{D_m})\) is quadratic, and
\begin{equation}
 N_{K/\mathbb Q}(y_+^2-4)=(y_+^2-4)(y_-^2-4)=(3m+7)^2-16.
 \label{fam:norm}
\end{equation}
For \(m=0\) this norm is \(33\), and for \(m\ge1\) it lies strictly
between \((3m+6)^2\) and \((3m+7)^2\). Hence \(y_+^2-4\) is not
a square in \(K\). The quartic is irreducible, with four real conjugates
\(\Lambda_m^{\pm1},\eta_m^{\pm1}\).
The real embedding that takes $\Lambda_m^{-1}$ to $\eta_m$ takes each
interval translation to its height. Since the embedding is injective,
the sums over distinct prefixes of a return word are distinct.
At level $j$, the return words have length $\asymp\Lambda_m^j$ and
the intervals in the tower over branch $a$ have length
$\ell^{(m)}_a/\Lambda_m^j$. The prefix counts and the estimates for
close returns therefore apply as for $m=0$. The permutation is unchanged,
so the suspension again has two simple saddles, the roof has logarithmic
singularities, and the integral of the closed form up to any point of a
return segment is uniformly bounded. The disjoint intervals in the proof
of Lemma~\ref{con:height} give \eqref{con:sharpheight} with exponent
$\log\eta_m/\log\Lambda_m$. Since $\eta_m<\sqrt{\Lambda_m}$, the
discrepancy exponent can be chosen less than $1/2$. For each fixed
$m$, with the same fibre and sufficiently large $\Omega_0$, the proof
of Theorem~\ref{main:existence} gives the asserted limits for smooth
observables.
\end{proof}

\section{Closed one-forms over the fixed surface flow}\label{bnd:section}

\subsection{Cohomology and bounded height cocycles}
For the exchange with $m=0$, a closed one-form $\vartheta$ has height
$H_t^\vartheta(x)=\int_0^t\vartheta(X)(K_vx)\,dv$ and mean
$\int_\Sigma\vartheta(X)\,d\mu_\Sigma$. For a regular $x\in I_a$, close
the orbit segment up to its first return by the horizontal segment back
to $x$ and denote the resulting cycle by $\gamma_a$. The row vector
$h=(\int_{\gamma_a}\vartheta)_{a=1}^5$ determines the growth of the
height under induction.

\begin{lemma}[Decomposition of the height]\label{bnd:cohomology}\label{bnd:stableheight}
There are analytic closed forms $\xi_+=\xi$ and $\xi_-$ whose period
vectors are left eigenvectors of $P$ with eigenvalues $\eta$ and
$\eta^{-1}$, respectively. Every mean-zero analytic closed form has a unique decomposition
\begin{equation}
 \vartheta=c\xi_++d\xi_-+q\omega+da,\qquad c,d,q\in\R ,
 \label{bnd:decomposition}
\end{equation}
where $a$ is analytic and unique up to an additive constant, and
$\omega(X)=0$. If the period vector of a smooth closed form is a left
eigenvector with eigenvalue $\rho$, $|\rho|<1$, then its height is
uniformly bounded. In particular,
\begin{equation}
 H_t^\vartheta=cH_t+E_t,\qquad \sup_{x,t}|E_t(x)|<\infty .
 \label{bnd:heightdecomposition}
\end{equation}
\end{lemma}

\begin{proof}
As in Section~\ref{con:construction}, $\int_{\gamma_a}\omega=-\delta_a$
and all periods of $\omega$ lie in $E=\mathbb Q(\Lambda)$. Each real
embedding $\sigma$ of $E$ therefore defines a cohomology class by the
period homomorphism $\gamma\mapsto-\sigma(\int_\gamma\omega)$. Its
values on the five cycles form the nonzero row vector
$h^\sigma=(\sigma(\delta_a))_a$. The return translation identity gives
$h^\sigma P=\sigma(\Lambda^{-1})h^\sigma$. These four row vectors
have distinct eigenvalues and are linearly independent. Evaluation on
the $\gamma_a$ is linear on cohomology, so their classes are independent.
Since $\Sigma$ has genus two, these classes form a basis of $H^1(\Sigma;\R)$.

Choose the harmonic representatives $\xi_\pm$ for eigenvalues
$\eta^{\pm1}$, retaining the earlier choice $\xi_+=\xi$. The identity
embedding gives the class of $-\omega$. For a closed form $\vartheta$
with period vector $h$, the return integral on $I_a$ differs from $h_a$
by the coboundary of a primitive on the section. Its mean per return is
$\int_I H^\vartheta_{f(x)}(x)\,dx=h\ell$. Integrating in suspension
coordinates gives the mean per unit time
$\mu_\Sigma(\vartheta(X))=h\ell/\bar f$.
As $P\ell=\Lambda\ell$, this vanishes for each of the three classes
with eigenvalues $\eta^{\pm1},\Lambda^{-1}$. They span the kernel of
the mean, since $\int_\Sigma\zeta(X)\Omega=\int_\Sigma\omega\wedge\zeta$
is nonzero at $\zeta=\operatorname{Im}dz$. The exact analytic remainder
has an analytic primitive, unique up to a constant.

If $|\rho|<1$, the contribution from the complete return words in
\eqref{con:segmentdecomposition} is bounded by a constant times
$\sum_{j\ge0}|\rho|^j$. The primitive on the section and the integrals
over the two end segments are bounded, as in Lemma~\ref{con:height}.
This bounds the height uniformly for positive and negative times.
The exact term $da$ contributes $a\circ K_t-a$.
\end{proof}

Lemma~\ref{bnd:boundedtransfer} gives ergodicity of the affine extension
for all the forms under consideration and expresses the bounded
remainder $E_t$ as a coboundary with a bounded transfer function,
so the decomposition also applies on the section.

Let $(B,\mu_B,K_t)$ be an ergodic probability-preserving flow and
let $N=\Gamma\backslash G$ have Haar probability $m_N$. For a bounded
measurable function $v_H$ on $B$, define
\[
 H_t(x)=\int_0^t v_H(K_vx)\,dv,\qquad
 U_t(x)=\int_0^t e^{H_v(x)}\,dv,\qquad g_t(x)=u_{U_t(x)}a_{H_t(x)} .
\]
Here $u_v$ is horizontal translation by $v$ and $a_h$ is dilation by
$e^h$. The skew product is $\Psi_t(x,y)=(K_tx,yg_t(x))$ on $B\times N$,
with product probability $m=\mu_B\otimes m_N$.

\begin{lemma}[Ergodicity and bounded cocycles]\label{bnd:escape}\label{bnd:boundedtransfer}
The flow $\Psi_t$ preserves $m$ and is ergodic. It is mixing on the
orthogonal complement of $L^2(B,\mu_B)$ in $L^2(B\times N,m)$.
Suppose that there is an invariant set of full measure on which
\begin{equation}
 \sup_{x,t}|H_t(x)|<\infty .
 \label{bnd:boundedheight}
\end{equation}
Then there is a bounded measurable transfer function $u$ on this set
such that $H_t=u\circ K_t-u$ for every $t$.
\end{lemma}

\begin{proof}
Affine multiplication gives the cocycle law, and right translation preserves
Haar probability. For each base point $x$, either $U_t(x)\to\infty$ as
$t\to\infty$, or $e^{H_t(x)}$ is integrable on $[0,\infty)$. In the latter
case the Lipschitz bound on $t\mapsto H_t(x)$ implies $H_t(x)\to-\infty$.
Thus $g_t(x)i=U_t(x)+i e^{H_t(x)}$ escapes compact subsets of
$\mathbb H^2$. By the Howe--Moore theorem \cite[Theorem~5.1]{HoweMoore},
matrix coefficients on $L^2_0(N,m_N)$ tend to zero along $g_t(x)$.
Dominated convergence gives mixing on tensors of bounded base functions
with centred fibre functions, hence on their closed span. Invariant vectors lie in the base
and are constant there by ergodicity of $K_t$.
Under \eqref{bnd:boundedheight}, $u(x)=-\limsup_{t\to\infty}H_t(x)$
is bounded. By continuity in $t$ the limsup may be taken over rational
times, so $u$ is measurable. The cocycle identity gives
$u(K_vx)=u(x)+H_v(x)$ for every $v$ on the stated invariant set.
\end{proof}

\subsection{Heights with an expanding component}
When $c\ne0$, the return integral of $\vartheta$ is cohomologous on
the section to the step function with value $ch_a$ on $I_a$ via a bounded
transfer function, as required in the estimates for close returns.

\begin{corollary}[Nonzero expanding component]\label{stat:logmodels}
In \eqref{con:flow}, replace the coefficient $\xi(X)$ by a smooth
function on the base. Suppose that its integral from $x\in I_a$ to
the first return is
\(a_0 h_a+\beta_*(\mathcal{T}x)-\beta_*(x)\), where $a_0\ne0$
and $\beta_*$ is bounded and measurable. If the integral up to any
point before the first return is uniformly bounded, then
Theorem~\ref{stat:flowwip} and the variance identities of
Proposition~\ref{stat:positivevariance} hold for the resulting flows.
In particular, suppose that $\vartheta$ is a mean-zero analytic closed
form with expanding coefficient $c\ne0$. For every positive smooth
function $k$, the flow of $V_\vartheta/k$ under $\nu_k$ satisfies the
joint WIP for smooth observables, and $b/k$ has positive limiting variance.
\end{corollary}
\begin{proof}
Proposition~\ref{con:occupation} bounds the number of close returns
for either sign of $a_0$. The new coefficient is bounded on the compact
base, so \eqref{con:uniformmodulus} holds. The uniform bound on the
height before a return gives $|U_s|\le Cf$ and
$r(g_s)\le C+2\log(1+f)$. Thus one can take $d=2$ in
Theorem~\ref{stat:flowwip}. The estimates on the base and on the
homogeneous fibre still hold, and $\beta_*$ enters only the return
estimate. The constants may depend on the choice of coefficient.

For $c\ne0$, Lemma~\ref{bnd:boundedtransfer} applied to the bounded
cocycle in \eqref{bnd:heightdecomposition} gives $E_t=v\circ K_t-v$.
The uniform bound holds at every point, so the formula for $v$ also
defines it on the section. By \eqref{con:heightreturn}, the return
integral on $I_a$ is $ch_a$ plus the coboundary of $c\beta+v|_I$.
The function $\vartheta(X)$ is bounded, and the integral of $\vartheta$
over any part of a return segment is uniformly bounded by the argument
for closed forms in Lemma~\ref{con:height}. The first assertion now
gives the joint WIP for smooth observables and positive variance for $b$.
Theorem~\ref{stat:timechange} gives the corresponding WIP for
$V_\vartheta/k$ and divides the limiting variance by $m_S(k)$ when
$b$ is replaced by $b/k$.
\end{proof}

\subsection{Bounded heights and the horocycle limit}
If $c=0$, \eqref{bnd:heightdecomposition} bounds $H_t$ uniformly.
Consequently $U_t=\int_0^t e^{H_v}\,dv$ is comparable to $t$ for $t>0$.
For the ordinary horocycle flow, Flaminio and Forni described the
deviations of smooth ergodic integrals in terms of invariant distributions
\cite{FF}. In the complementary series, Bufetov and Forni identified the
functional limit for observables on which the leading invariant distribution
is nonzero \cite[Theorem~1.4 and Remark~1.4]{BF}. Another proof of the
fixed-time law is due to Ravotti \cite[Theorem~4]{Ravotti}.
Fix the spherical observable $b$ of Proposition~\ref{stat:positivevariance},
with eigenvalue $s(1-s)$ and $1/2<s<1$. View $b$ also as an observable on
$B\times N$ by projection. Let $\mathcal Z_b$ denote the limiting
process of $T^{-s}\int_0^{Tt}b(yu_v)\,dv$ under $m_N$ for the
ordinary horocycle flow.

\begin{theorem}[Limit for bounded heights]\label{bnd:boundedlimit}
In the setting of Lemma~\ref{bnd:escape}, suppose that $B$ is compact
and \eqref{bnd:boundedheight} holds, with bounded transfer function $u$.
The process $\mathcal Z_b$ is centred, has continuous paths and satisfies
$\Var(\mathcal Z_b(1))>0$. Under $m$,
\begin{equation}
 T^{-s}\int_0^{Tt}b\circ\Psi_v\,dv\ \Longrightarrow\
 \mathfrak a_s(u)\mathcal Z_b(t)\quad\text{in }C([0,1]),\qquad
 \mathfrak a_s(u)=\mu_B(e^{(1-s)u})\,\mu_B(e^u)^{s-1}.
 \label{bnd:functionallimit}
\end{equation}
The factor $\mathfrak a_s(u)$ lies in $(0,1]$ and is invariant under
addition of a constant to $u$. The second moments converge at each fixed
time. In particular,
\begin{equation}
 T^{-2s}\Var_m\!\left(\int_0^T b\circ\Psi_v\,dv\right)
 \longrightarrow \mathfrak a_s(u)^2\Var(\mathcal Z_b(1))>0.
 \label{bnd:secondmoment}
\end{equation}
Suppose that $\Psi$ is a smooth flow on a compact manifold, generated
by $V$. Given a positive smooth function $k$, let $\Phi$ be the flow of
$V/k$ with invariant probability $\nu_k=km/m(k)$. Under $\nu_k$,
\begin{equation}
 T^{-s}\int_0^{Tt}(b/k)\circ\Phi_v\,dv\ \Longrightarrow\
 m(k)^{-s}\mathfrak a_s(u)\mathcal Z_b(t)\quad\text{in }C([0,1]).
 \label{bnd:clocklimit}
\end{equation}
For both $b$ under $\Psi$ and $b/k$ under $\Phi$, the family of laws
of the integrals up to time $T$, divided by $\sqrt T$, is not tight.
\end{theorem}

\begin{proof}[Proof of Theorem~\ref{bnd:boundedlimit}]
We compare the horocycle integrals and the integrals for the affine
extension in the line model of the complementary series
\cite[Sections~3.1 and~4.1--4.2]{He2024}. The complementary-series
parameter in He's normalisation is $2s-1$. The real Hilbert space
$\mathcal H_s$ is the completion
of $C_c^\infty(\R;\R)$ for the norm given by
\begin{equation}
 \|f\|_s^2=\kappa_b\iint f(r)f(q)|r-q|^{2s-2}\,dr\,dq .
 \label{bnd:kernel}
\end{equation}
A spherical vector is $f_s(r)=(1+r^2)^{-s}$. The affine group acts by
\begin{equation}
 \pi_s(u_v a_h)f(r)=e^{-sh}f(e^{-h}(r-v)).
 \label{bnd:lineaction}
\end{equation}
For real $h\in L^1(\R)\cap L^\infty(\R)$, consider the two regions
$|r-q|<d$ and $|r-q|\ge d$ in \eqref{bnd:kernel}. The integrals
of $|h(r)h(q)||r-q|^{2s-2}$ over these regions are bounded by
$C_s\|h\|_1\|h\|_\infty d^{2s-1}$ and $\|h\|_1^2d^{2s-2}$,
respectively. For $h\ne0$, the choice $d=\|h\|_1/\|h\|_\infty$ gives
\[
 \|h\|_s^2\le C_s\kappa_b\|h\|_1^{2s}\|h\|_\infty^{2-2s}.
\]
By truncation and smoothing, $f_s$ and interval indicators belong to
$\mathcal H_s$. Choose the constant $\kappa_b$ so that
$\|f_s\|_s=\|b\|_{L^2(m_N)}$. The radial eigenfunction equation in
the proof of Proposition~\ref{stat:positivevariance} identifies the
normalised spherical coefficients of $f_s$ and $b$. Thus their
translates have the same Gram matrices. Irreducibility of the line
model gives an isometry $\mathcal J_s$ onto the closed span of the
translates of $b$ in $L^2(m_N)$, taking $\pi_s(g)f_s$ to $b(\cdot\,g)$.
On the probability space $(N,m_N)$, define
\begin{equation}
 \mathcal Z_b(t)=M_s\mathcal J_s1_{[0,t]}\quad(t\ge0),\qquad
 M_s=\int_\R f_s(r)\,dr>0.
 \label{bnd:process}
\end{equation}
Here $M_s$ is the value of the translation-invariant functional
$f\mapsto\int_\R f$ on the spherical vector. The process is centred
since the translates of $b$ are centred.
Applied to the indicator of $[v,t]$, \eqref{bnd:kernel} gives
$\Var(\mathcal Z_b(t)-\mathcal Z_b(v))=M_s^2\kappa_b|t-v|^{2s}/[s(2s-1)]$.
Since $2s>1$, Kolmogorov's continuity theorem gives a continuous
version. Dilation in \eqref{bnd:lineaction}
and Haar invariance give $\mathcal Z_b(\lambda\,\cdot)\stackrel{\rm law}
=\lambda^s\mathcal Z_b$ for $\lambda>0$.

For fixed $x$, Haar invariance preserves the conditional law of the
normalised path when we translate the initial fibre point by
$a_{-\log T}$. In the line model
\eqref{bnd:lineaction}, the translated path at time $t$ is
$\mathcal J_s w_t$, where $w_t=w_{T,x,t}$ is given by
\[
 w_t(r)=\int_0^{Tt}e^{-sH_v(x)}
           f_s\!\left(e^{-H_v(x)}(Tr-U_v(x))\right)\,dv .
\]
For $j\in\{1,1-s\}$ let $m_j=\mu_B(e^{ju})$ and $l_j(x)=m_j e^{-ju(x)}$.
The transfer identity and Birkhoff's theorem give, for almost every $x$
and uniformly on compact time intervals,
\begin{equation}
 D_{j,T}(t):=T^{-1}\int_0^{Tt}e^{jH_v}\,dv\ \longrightarrow\ l_j(x)t .
 \label{bnd:baseclock}
\end{equation}
Uniformity follows because the error in each ergodic integral is $o(v)$
at time $v$ and hence uniformly $o(T)$ on $[0,CT]$. For $\psi\in C_c(\R)$
a change of variables gives
\[
 \int w_t\psi
 =\int_0^t\int_\R f_s(q)\,
 \psi\!\left(D_{1,T}(v)+e^{H_{Tv}}q/T\right)dq\,dD_{1-s,T}(v)
 \ \longrightarrow\ M_s l_{1-s}\int_0^t\psi(l_1v)\,dv .
\]
On bounded $q$-intervals the argument of $\psi$ converges to $l_1v$
uniformly in $v\in[0,t]$, since the height is bounded. The integral of
$f_s$ over the complement of these intervals tends to zero as they
increase to $\R$, and \eqref{bnd:baseclock} gives weak convergence of the
Stieltjes measures on $[0,t]$. Thus the limit of $\int w_t\psi$ is
$\int w_t^*\psi$, where $w_t^*=A_x1_{[0,l_1t]}$ and $A_x=M_sl_{1-s}/l_1$.

For $0\le v<t$, the difference $h=w_t-w_v$ is nonnegative and has mass
$M_s(D_{1-s,T}(t)-D_{1-s,T}(v))\le C(t-v)$. To bound its supremum
norm, change variables from time to horizontal displacement using
$dU=e^H\,dv$. The resulting integrand is bounded by $Cf_s(Tr-U)$,
so $\|h\|_\infty$ is bounded uniformly in $x,v,t,T$. For $t$ in a
bounded interval and $r$ outside a fixed compact set we also have
\begin{equation}
 0\le w_t(r)\le CT^{1-2s}(1+|r|)^{-2s}\qquad(T\ge1).
 \label{bnd:tail}
\end{equation}
It follows that the measures $w_t(r)\,dr$ are tight. In the energy
\eqref{bnd:kernel} of $w_t-w_t^*$, the integral of the absolute value
over $|r-q|<d$ is $O(d^{2s-1})$ uniformly in $T$. Away from the
diagonal the kernel is bounded and continuous. Applying a continuous
cutoff near the diagonal, passing to the limit in the product measures,
and then taking $d\downarrow0$, we obtain
\begin{equation}
 w_t\longrightarrow w_t^*\quad\text{in }\mathcal H_s .
 \label{bnd:stronglimit}
\end{equation}
Applying the kernel bound for $\|h\|_s$ to $h=w_t-w_v$ gives
$\|w_t-w_v\|_s^2\le C|t-v|^{2s}$.
Kolmogorov's tightness criterion now applies to the paths. For fixed
$t$ the bound is uniform in $x$, so \eqref{bnd:stronglimit} and
dominated convergence give convergence in $L^2(m)$ of the translated
random variables. Since $l_j(x)=m_j e^{-ju(x)}$,
\begin{equation}
 A_xl_1^s/M_s=m_{1-s}m_1^{s-1}=\mathfrak a_s(u).
 \label{bnd:amplitude}
\end{equation}
By \eqref{bnd:lineaction},
$\mathcal J_s w_t^*=\mathfrak a_s(u)\mathcal Z_b(t)(\,\cdot\,a_{\log l_1})$.
For each $x$, the same translation of the fibre appears at every time.
Haar invariance thus identifies all finite-dimensional distributions,
and tightness gives the asserted path limit. The second-moment limit
follows from convergence in $L^2(m)$. Concavity of $z^{1-s}$ gives
$\mathfrak a_s(u)\le1$, and the factors due to an additive constant in
$u$ cancel. When $H=0$ this gives the limit for the ordinary horocycle
flow.

The path comparison in the proof of Theorem~\ref{stat:timechange} applies
with normalisation $T^s$. Under $\nu_k$ the limiting path is
$\mathfrak a_s(u)\mathcal Z_b(\,\cdot\,/m(k))$. Self-similarity gives
\eqref{bnd:clocklimit}. Since $s>1/2$, tightness after division by
$\sqrt T$ would force the limit of the $T^{-s}$-normalised integral
at $t=1$ to vanish.
\end{proof}

\subsection{Proof of the fixed-base classification}
\begin{proof}[Proof of Theorem~\ref{main:criterion}]
The surface flow is ergodic for $\mu_\Sigma$ since it is, up to a null
set, a suspension over the ergodic exchange $\mathcal T$.
Lemma~\ref{bnd:escape} with $B=\Sigma$ and $v_H=\vartheta(X)$ gives
ergodicity of the affine flow under $m_S$. Its time change,
generated by $V_\vartheta/k$, is ergodic under $\nu_k=km_S/m_S(k)$. By
\eqref{bnd:heightdecomposition} and \eqref{con:uniformheight}, the height
is uniformly sublinear, so Proposition~\ref{con:entropy} gives zero
topological entropy for the affine flow. For each invariant probability
$\rho$ of this flow, the time change with function $k$ preserves
$k\rho/\rho(k)$ and divides the metric entropy by $\rho(k)$
\cite{Abramov}. Taking the reciprocal function gives the inverse
correspondence of invariant probabilities. Thus every invariant probability
of the new flow $\Phi$ has zero time-one entropy. If $\zeta$ is invariant under
$\Phi_1$, the average $\int_0^1(\Phi_t)_*\zeta\,dt$ is flow invariant.
Each translate has the same $\Phi_1$-entropy as $\zeta$ by conjugacy.
By the ergodic decomposition formula their average has that entropy
as well. The variational principle now gives $h_{\rm top}(\Phi_1)=0$.

If $c\ne0$, Corollary~\ref{stat:logmodels} gives the joint WIP for
smooth observables under $\nu_k$ and positive limiting variance for $b/k$.
For the time-one map, take the auxiliary circle extension of the affine
flow. Choose the central speed $\Omega_0$ so that the function $k_\circ$
in \eqref{con:clock} is positive. The first return map on $p=0$ is the
time-one map of $V_\vartheta/k_\circ$. Corollary~\ref{stat:sectionwip}
and the argument for iterates in the proof of Theorem~\ref{stat:five}
give the WIP and an observable of positive limiting variance for the
time-one map and for each time-$1/m$ map.

When $c=0$, the height is uniformly bounded and
Theorem~\ref{bnd:boundedlimit} gives the path limit for $b/k$. Its
integrals after division by $\sqrt T$ are not tight, so neither the
scalar CLT nor the WIP holds for this observable. For $h\ne0$, the observable $J_h=\int_0^h(b/k)\circ\Phi_v\,dv$ is smooth,
centred under $\nu_k$, and analytic when $k$ is analytic. Its $n$-term
sum under $\Phi_h$ is the integral up to $nh$. After division by $n^s$
its law tends to the law at time one in \eqref{bnd:clocklimit}
multiplied by $|h|^s$, with the sign reversed for $h<0$ by stationarity.
Consequently the laws of the sums divided by $\sqrt n$ are not tight.
\end{proof}

\subsection{Further questions}\label{end:scope}
What is the least dimension of a manifold carrying a flow as in
Theorem~\ref{main:existence}? Can such a flow occur on a compact regular
energy hypersurface of an autonomous Hamiltonian, with its normalised
microcanonical measure? For these flows, rates of
convergence in the CLT and an almost sure invariance principle remain
open. For the fixed surface flow, the mean-zero cohomology classes
giving the WIP form the complement of the hyperplane $c=0$. It is
unknown whether the WIP persists under more general perturbations.

\appendix

\section{Growth of the limiting variance as the height tends to zero}\label{var:section}

Fix a positive smooth function $k$ and consider the family of forms
$c\xi_+$. For $c\ne0$ the observable $b/k$ satisfies the CLT, and at
$c=0$ its fluctuations are of order $T^s$.
Let $H_t=H_t^{\xi_+}$ and let $\Psi_t^c$ be the flow generated by
$V_c=X+c\xi_+(X)A+U$. Its affine cocycle is
$g_t^c=u_{U_t^c}a_{cH_t}$, where $U_t^c=\int_0^t e^{cH_v}\,dv$.
The height exponent is $\alpha_h=\log\eta/\log\Lambda$. For the
eigenvalue $s(1-s)$ of $b$, define $\delta=1-s$, $\alpha_s=2\delta$
and $\beta_s=1-\alpha_s=2s-1$.

\begin{theorem}[Variance bounds]\label{var:power}
Fix a positive smooth function $k$ on $S$. For $c\ne0$, let
$\sigma_c^2(b/k)$ denote the limiting variance of $b/k$ for the flow
of $V_c/k$ with invariant probability $\nu_k=km_S/m_S(k)$. For some $c_0\in(0,1)$,
\begin{equation}
 \sigma_c^2(b/k)\asymp |c|^{-\beta_s/\alpha_h}\quad(0<|c|\le c_0),\qquad
 \lim_{c\to0}\frac{\log\sigma_c^2(b/k)}{\log(1/|c|)}=\frac{2s-1}{\alpha_h}.
 \label{var:powerbounds}
\end{equation}
The constants are uniform if we add to $c\xi_+$ an analytic form in
the contracting direction, an exact analytic form, or a sum of the two,
provided the associated height cocycles have a common uniform bound.
For any uniformly bounded additive perturbation of the height, the same
bounds hold for the correlation integral in \eqref{var:gaussianvariance}.
They therefore hold for the limiting variance whenever the correlation
formula applies.
\end{theorem}

\begin{proof}
Let $C_c(t)=\int_S b\, b\circ\Psi^c_t\,dm_S$ denote the correlation
function of $b$ for the flow of $V_c$. Corollary~\ref{stat:logmodels}
expresses its limiting variance as the integral of $C_c$ over $\R$.
Thus \eqref{stat:clockvariance} gives
\begin{equation}
 \sigma_c^2(b/k)=\frac{2}{m_S(k)}\int_0^\infty C_c(t)\,dt,\qquad
 C_c(t)=\|b\|_2^2\int_\Sigma\varphi_s(g_t^c)\,d\mu_\Sigma>0 .
 \label{var:gaussianvariance}
\end{equation}
We use the height estimate \eqref{con:heightincrement} and the decay
of the spherical function,
\begin{align}
 |H_{v+t}-H_v|&\le C(1+|t|)^{\alpha_h}, \label{var:heightmodulus}\\
 \varphi_s(g)&\asymp e^{-\delta r(g)} . \label{var:spherical}
\end{align}
For $r\ge1$ and $|\theta|\le\pi$, the denominator in
\eqref{stat:spherical-coefficient} is comparable to $e^{-r}+e^r\theta^2$.
The substitution $\theta=e^{-r}q$ gives \eqref{var:spherical} since
$s>1/2$. For an affine element $u_Ua_H$, \eqref{con:distance} gives
\begin{equation}
 2\cosh r(u_Ua_H)=e^H+e^{-H}+U^2e^{-H}.
 \label{bnd:distance}
\end{equation}
Adding a height bounded in absolute value by $B$ multiplies
$e^H$ and $U=\int_0^t e^{H_v}\,dv$ by factors in $[e^{-B},e^B]$
for $t>0$. The three terms on the right of \eqref{bnd:distance} thus
change by factors between $e^{-3B}$ and $e^{3B}$. By
\eqref{var:spherical} the original and perturbed correlations are
comparable uniformly in $t$, which gives the perturbation assertion
once \eqref{var:powerbounds} is proved. For zero height, $U=t$ and
$2\cosh r=2+t^2$. If the height is uniformly bounded up to time $t$,
comparison with zero height shows that the correlation of $b$ at time
$t$ is comparable to $(1+t)^{-\alpha_s}$.

Choose the induction level $n=n(c)$ so that $1\le |c|\eta^n<\eta$.
The sum of the heights over a level-$n$ return word for $a$ is
$c\eta^n h_a$, and the length
of the word is comparable to $\tau=\tau(c)=\Lambda^n$. Thus
\begin{equation}
 |c|^{-1/\alpha_h}\le \tau<\Lambda |c|^{-1/\alpha_h}.
 \label{var:scale}
\end{equation}
By \eqref{var:heightmodulus}, $|cH_v|$ is uniformly bounded for
$0\le v\le\tau$. Comparison with zero height yields
\begin{equation}
 C_c(t)\asymp(1+t)^{-\alpha_s}\qquad(0\le t\le \tau).
 \label{var:earlycorrelation}
\end{equation}
Integrating over $[0,\tau]$ gives a lower bound of order
$\tau^{1-\alpha_s}=\tau^{2s-1}$ for the variance integral. To bound
the integral over $[\tau,\infty)$, set $t=\tau u$ and conjugate by the
dilation that divides horizontal displacements by $\tau$, giving
\begin{equation}
 \widetilde g_u=a_{-\log \tau}g^c_{\tau u}a_{\log \tau}
 =u_{U^c_{\tau u}/\tau}a_{cH_{\tau u}},\qquad U^c_{\tau u}/\tau=\int_0^u e^{cH_{\tau v}}dv .
 \label{var:rescaledcocycle}
\end{equation}
Let $\widetilde C_c(u)=\|b\|_2^2\int_\Sigma\varphi_s(\widetilde
g_u)\,d\mu_\Sigma$. For $t\ge\tau$, let $M=\max_{0\le v\le t}cH_v$.
There is an interval of length $\tau/2$ in $[0,t]$ with one endpoint
at a maximiser. By \eqref{var:heightmodulus}, $cH_v\ge M-O(1)$ there.
Consequently $U_t^c/\tau\gtrsim e^M\ge\max(1,e^{cH_t})$.
For $\widetilde g_{t/\tau}$ the last term in \eqref{bnd:distance}
therefore bounds the other two up to a constant. Passing back to $g_t^c$
multiplies that term by $\tau^2$. Since $2\cosh r\asymp e^r$,
\begin{equation}
 r(g_t^c)=2\log \tau+r(\widetilde g_{t/\tau})+O(1),\qquad
 C_c(t)\asymp \tau^{-\alpha_s}\widetilde C_c(t/\tau)\quad(t\ge \tau).
 \label{var:radialseparation}
\end{equation}

By \eqref{var:radialseparation}, a bound on
$\int_1^\infty\widetilde C_c(u)\,du$ independent of $c$ gives the
required upper bound for the variance integral.
For any induction level $n\ge0$, let $\tau=\Lambda^n$. The dilation
$x=\tau y$ identifies the induced exchange on $I/\tau$ with $\mathcal T$
on $I$. After dividing time by $\tau$, the roof function is
\begin{equation}
 F_n(x)=\tau^{-1}\sum_{i=0}^{q_{n,a}-1} f(\mathcal{T}^i(x/\tau)),\qquad
 q_{n,a}=|w^n(a)|\asymp \tau\quad(x\in I_a),
 \label{var:inducedroof}
\end{equation}
so $F_n\ge f_* \min_a(q_{n,a}/\tau)\ge f_{**}>0$ uniformly in $n$.
Let $Q_n=\max_a q_{n,a}$. Applying Jensen's inequality to each return
sum and integrating over the disjoint tower levels gives
$\int_I F_n^p\,dx\le(Q_n/\tau)^{p-1}\int_I f^p\,dx$ for $1\le p<\infty$,
with equality at $p=1$. Thus $\int_I F_n\,dx=\bar f$ and
$\sup_n\|F_n\|_p<\infty$. More precisely, if $l_a$ is the left endpoint
of $I_a$ and $0<u<\ell_a$, then
\begin{equation}
 F_n(l_a+u)\le C+C\tau^{-1}\big(\log^+(1/u)+\log^+(1/(\ell_a-u))\big).
 \label{var:roofenvelope}
\end{equation}
Indeed, each level of the tower over $I_a/\tau$ has width
$d=\ell_a/\tau$ and contains no singularity in its interior. Order the
levels on each side of a given singularity by increasing distance from
it. The $j$th level is at distance at least $(j-1)d$, so the total
logarithmic contribution from $j\ge2$ is bounded by
$\sum_{j\ge1}\log^+(1/(jd))\le1/d$. On the nearest level the orbit point
is at least $u/\tau$ or $(\ell_a-u)/\tau$ from the singularity, according
to the side. Summing over the singularities gives \eqref{var:roofenvelope}.

At the induction level $n=n(c)$, \eqref{con:heightreturn} gives the
height at the first return to the rescaled section as
\begin{equation}
 c\eta^n h_a+\beta_{c,n}(\mathcal{T}x)-\beta_{c,n}(x),\qquad \beta_{c,n}(x)=c\beta(x/\tau).
 \label{var:inducedheight}
\end{equation}
The height before this return is uniformly bounded by
\eqref{con:wordoscillation} and the bound between successive visits
to the original section. On arbitrary intervals \eqref{var:heightmodulus}
gives
\begin{equation}
 |c(H_{\tau(v+u)}-H_{\tau v})|\le C|c|(1+\tau|u|)^{\alpha_h}\le C'(1+|u|^{\alpha_h}).
 \label{var:uniformincrements}
\end{equation}
The lower bound on $F_n$, the bounded coboundary in
\eqref{var:inducedheight}, the inequalities $1\le |c|\eta^n<\eta$
and \eqref{var:uniformincrements} verify the hypotheses of
Proposition~\ref{con:occupation} with constants independent of $c$.
Let $\widetilde G_j(x)$ be the rescaled cocycle after $j$ returns
starting at $x/\tau$. By Proposition~\ref{con:uniformoccupation}, for all
$q>2$, $w\in L^q(I)$ and $0<\epsilon\le1$,
\begin{equation}
 \sum_{j\ge0}\int |w(x)w(\mathcal{T}^jx)|e^{-\epsilon r(\widetilde G_j(x))}dx
 \le C_q(1+\epsilon^{-1})^{2\kappa_0(1-1/q)}\|w\|_q^2 .
 \label{var:weightedoccupation}
\end{equation}

Let $\widetilde c_j$ be the covariance in \eqref{stat:positive-passage}
for the rescaled return integrals. For $0\le v\le F_n$ the bounded
height gives $r(\widetilde g_v)\le C+2\log(1+F_n)$. The triangle
inequality for hyperbolic distance and \eqref{var:spherical} thus give
\[
 0\le\widetilde c_j(x)\le Cw(x)w(\mathcal{T}^jx)
             e^{-\delta r(\widetilde G_j)},\qquad
 w=(1+F_n)^{1+2\delta}.
\]
The $L^q$ norms of $w$ are uniformly bounded. As in the proof of
Proposition~\ref{stat:positivevariance}, decompose the time integral
according to the returns to the section. The coordinate changes $x=\tau y$
and $u=v/\tau$ preserve the product of the transverse measure and time,
and the integrated covariances at lags $j$ and $-j$ agree.
Equation~\eqref{var:weightedoccupation} therefore gives
\begin{equation}
 \int_\R\widetilde C_c(u)\,du=\bar f^{-1}\sum_{j\in\Z}\int_I\widetilde c_j(x)\,dx\le C
 \label{var:suspensionidentity}
\end{equation}
uniformly in $c$. By \eqref{var:earlycorrelation},
$\int_0^\tau C_c(t)\,dt\asymp\tau^{1-\alpha_s}$. By
\eqref{var:radialseparation} the remaining integral is bounded by
$C\tau^{1-\alpha_s}\int_1^\infty\widetilde C_c(u)\,du$. Since
$1-\alpha_s=\beta_s$, equations \eqref{var:gaussianvariance} and
\eqref{var:scale} give the result.
\end{proof}

\begin{corollary}[A lower bound on the observation time]\label{var:timescale}
For $k=1$, let $I_T^c b=\int_0^T b\circ\Psi_t^c\,dt$.
With $\tau(c)$ as in \eqref{var:scale}, uniformly for
$0<|c|\le c_0$ and $1\le T\le \tau(c)$,
\begin{equation}
 \|I_T^c b\|_2^2\asymp T^{2s},\qquad
 \left\|\frac{I_T^c b}{\sigma_{V_c}(b)\sqrt T}\right\|_2^2
 \le C(T/\tau(c))^{2s-1}.
 \label{var:subscale}
\end{equation}
In particular, if $T\to\infty$, $c\to0$ and $T=o(|c|^{-1/\alpha_h})$,
then $I_T^c b/(\sigma_{V_c}(b)\sqrt T)\to0$ in $L^2(m_S)$.
\end{corollary}

\begin{proof}
Stationarity gives $\|I_T^c b\|_2^2=2\int_0^T(T-t)C_c(t)\,dt$.
By \eqref{var:earlycorrelation} this integral is comparable to
$T^{2-\alpha_s}$. For the lower bound, integrate over $0\le t\le T/2$,
where $T-t\ge T/2$. Dividing by
$T\sigma_{V_c}^2(b)\asymp T\tau^{2s-1}$ gives \eqref{var:subscale}.
\end{proof}

It remains open which growth rates of $T$ as $c\to0$ suffice for a
uniform Gaussian limit, and whether $|c|^{\beta_s/\alpha_h}\sigma_c^2(b/k)$
converges to a constant.

\section*{AI use declaration}

OpenAI's ChatGPT 6 was used in discussions of several local estimates and in checking finite algebraic calculations. With the Rauzy path and return words supplied by the authors, it assisted with the matrix calculations in Lemma 2.1 and Corollary 8.4. For the continuation count in Lemma 4.1, it suggested using the actual growth \(\lvert w^k(a)\rvert\asymp\Lambda^k\) of the substitution words in place of the bound obtained from the longest substitution word. This gives the sharper exponent \(\kappa_*=\log_\eta\Lambda\) in place of \(\kappa_0=\log_\eta 12\). The authors checked this refinement, including the uniformity required in the lemma.

ChatGPT 6 also assisted in checking the exponent and summability conditions linking Theorem 6.1 to Theorem 7.4, particularly the deduction of the scalar central limit theorem for \(C^5\) observables. These discussions refined estimates within a proof strategy developed by the authors. The authors independently checked all suggestions incorporated into the paper and take responsibility for the results, proofs, and final manuscript.

\end{document}